\documentclass[11pt]{article}

\usepackage[a4paper,margin=1in]{geometry}
\usepackage{amsmath,amssymb,amsthm,amsfonts}
\usepackage{graphicx}
\usepackage{float}
\usepackage{hyperref}
\usepackage{algorithm}
\usepackage{algpseudocode}

\newtheorem{theorem}{Theorem}[section]
\newtheorem{proposition}[theorem]{Proposition}
\newtheorem{lemma}[theorem]{Lemma}
\newtheorem{corollary}[theorem]{Corollary}
\theoremstyle{definition}
\newtheorem{definition}[theorem]{Definition}

\theoremstyle{remark}
\newtheorem{remark}[theorem]{Remark}

\newcommand{\R}{\mathbb{R}}
\newcommand{\C}{\mathbb{C}}
\newcommand{\N}{\mathbb{N}}
\newcommand{\Z}{\mathbb{Z}}
\newcommand{\Kst}{\mathcal{K}^{*}}

\expandafter\def\expandafter\normalsize\expandafter{\normalsize\setlength{\abovedisplayskip}{11pt plus 3pt minus 3pt}\setlength{\belowdisplayskip}{11pt plus 3pt minus 3pt}\setlength{\abovedisplayshortskip}{7pt plus 3pt minus 2pt}\setlength{\belowdisplayshortskip}{9pt plus 3pt minus 3pt}}

\title{Neural approximation of Neumann--Poincar\'e operators in the operator norm}

\author{Doosung Choi\thanks{Department of Mathematics, Applied Mathematics and Statistics, Case Western Reserve University, Cleveland, OH 44106, USA (doosung.choi@case.edu).}
\and Dohyeong Han\thanks{Department of Mathematical Sciences, Korea Advanced Institute of Science and Technology, Daejeon 34141, Republic of Korea (dohyeonghan@kaist.ac.kr, mklim@kaist.ac.kr).}
\and Mikyoung Lim\footnotemark[2]}

\date{}

\begin{document}

\maketitle

\begin{abstract}
We investigate the approximation of Neumann--Poincar\'e (NP) operators by neural networks in the operator norm, uniformly over a class of planar shapes. Since the NP operators of different shapes act on different function spaces, we transform them to operators on a fixed space by means of a parametrization of the boundary. In this framework, we characterize the families of operators that can be approximated by DeepONets and Fourier neural operators (FNOs) in the operator norm, and we prove that the NP operator is approximated by both networks uniformly over the class of shapes. As a consequence, all eigenvalues of the NP operator and the solution operators of transmission problems are also approximated uniformly. Furthermore, we express the kernel of the NP operator by the logarithmic derivative of a function that depends linearly on the parametrization. This leads to an algebraic convergence rate together with a bound on the size of both networks, and a matching lower bound shows that the rate is optimal for a given truncation of the Fourier series. Numerical experiments separate the error of the truncation from the error of the training, and they show that the choice of the loss function affects the error in the operator norm.
\end{abstract}



\section{Introduction}
Neural networks are widely used to approximate functions and solutions of partial differential equations. Their theoretical basis is provided by the universal approximation theorems, which guarantee that networks with one hidden layer approximate any continuous function on a compact set \cite{Cybenko:1989:ASS,Hornik:1989:MFN}. Leshno et al.\ \cite{Leshno:1993:MFN} showed that this holds for every continuous activation function that is not a polynomial. These results have been extended in various directions, including quantitative error bounds for the activation function $\tanh$ \cite{DeRyck:2021:AFT} and error estimates based on wavelet frames for a wide class of activation functions \cite{Hur:2026:PWB}. Neural networks have also been applied to forward and inverse problems \cite{Raissi:2019:PINN}, for example, to the design of neutral inclusions of general shape \cite{Cho:2026:CMB} and to the identification of the shape of a scatterer from far-field data \cite{Lee:2027:BOA}.

Operator learning extends this approach to maps between function spaces. Chen and Chen \cite{Chen:1995:UAN} proved a universal approximation theorem for nonlinear operators, and Lu et al.\ \cite{Lu:2021:LDU} introduced the DeepONet based on this result. Another widely used architecture is the Fourier neural operator (FNO) \cite{Li:2021:FNO}, which belongs to the class of neural operators \cite{Kovachki:2023:NOL}. The universal approximation property of these networks has been established uniformly over compact sets of input functions \cite{Chen:1995:UAN,Godeke:2025:NUO,Kovachki:2021:UAE} and in the mean square sense with respect to a probability measure on the input functions \cite{Lanthaler:2022:EED}. For problems on domains of variable shape, operator learning has been combined with deformations to a reference domain \cite{Li:2023:FNL,Xiao:2026:DBF,Yin:2024:SFL} and with boundary integral equations \cite{Han:2026:GGN,Meng:2024:SPD}.

For linear operators, a natural measure of the error is the operator norm. However, the errors in the theorems above control neither the operator norm nor the eigenvalues. As a standard example, let
$$
A_n[u](t)=\hat u_n\,e^{int}\qquad\mbox{for}\qquad u(t)=\sum_{k\in\Z}\hat u_k\,e^{ikt}\in L^2(0,2\pi).
$$
As $n\to\infty$, $A_n[u]$ converges to zero uniformly on every compact subset of $L^2(0,2\pi)$, whereas the operator norm of $A_n$ is $1$ and $1$ is an eigenvalue of $A_n$ for all $n\in\N$. In contrast, an error bound in the operator norm is uniform over all input functions of unit norm, and by the min--max principle, it also bounds the errors of the eigenvalues of compact self-adjoint operators. However, such an approximation is more restrictive, and a universal approximation theorem in the operator norm does not hold for general bounded linear operators \cite{deFeo:2026:UAN}. For the Dirichlet-to-Neumann map, neural approximations have been obtained in a mean square sense \cite{Castro:2024:CPD}, in a Hilbert--Schmidt norm uniformly over a class of conductivities \cite{Kow:2026:QAT}, and on planar domains of variable shape after the principal part is separated \cite{Ling:2026:PPD}. We also refer to \cite{deHoop:2021:DLA} for networks whose inputs are linear operators.

In this paper, we focus on the Neumann--Poincar\'e (NP) operator, a boundary integral operator that arises in the layer potential technique for boundary value problems and transmission problems \cite{Ammari:2009:LPT,Verchota:1984:LPR}. By Plemelj's symmetrization principle, it is self-adjoint with respect to an inner product defined by the single-layer potential \cite{Kang:2016:SPN,Khavinson:2007:PVP}. If the boundary is smooth, the NP operator is compact, so that its nonzero spectrum consists of eigenvalues that can accumulate only at zero, whereas its essential spectrum contains an interval if the boundary has corners \cite{Perfekt:2017:ESN}. The spectral properties of the NP operator have been studied extensively due to their applications, including the plasmon resonance of nanoparticles \cite{Ammari:2017:MAP,Ando:2016:APR,Kang:2017:SRN,Mayergoyz:2005:EPR} and the cloaking by anomalous localized resonance \cite{Ammari:2013:STN}. In two dimensions, the decay rate of the eigenvalues depends on the smoothness of the boundary \cite{Ando:2018:ENP,Jung:2020:DEE}. Moreover, Jung and Lim \cite{Jung:2021:SEL} derived a matrix representation of the NP operator by using the exterior conformal mapping of the domain, and the finite sections of this matrix were used to compute the spectrum for various shapes \cite{Cherkaev:2022:GSE}. Such a computation is carried out for each shape separately.

We investigate the approximation of the map from a shape to its NP operator by neural networks. Let $\Omega$ be a bounded and simply connected domain in $\R^2$ with smooth boundary. The NP operator is defined by
$$
\Kst_{\partial\Omega}[\varphi](x)=\frac1{2\pi}\int_{\partial\Omega}\frac{(x-y)\cdot\nu(x)}{|x-y|^2}\,\varphi(y)\,|dy|,\qquad x\in\partial\Omega,
$$
where $\nu$ is the outward unit normal vector on $\partial\Omega$. Our objective is to construct neural networks whose input is the shape of $\Omega$ and whose output is an operator that is close to $\Kst_{\partial\Omega}$ in the operator norm, uniformly over a class of shapes. To the best of our knowledge, the approximation of the NP operator and its eigenvalues by neural networks has not been studied before.

\begin{figure}[t]
\centering
\includegraphics{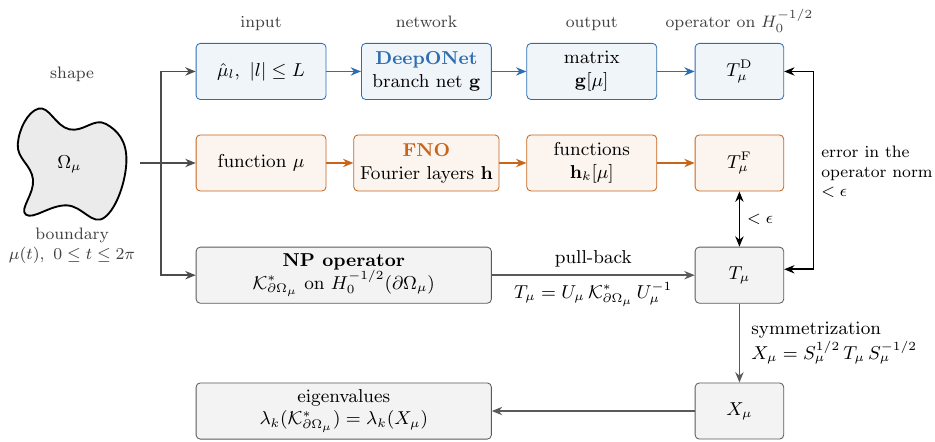}
\caption{Overview. The NP operator $\Kst_{\partial\Omega_\mu}$ is transformed to $T_\mu$ on the fixed space $H^{-1/2}_0$, where it is compared with the operators given by the DeepONet and the FNO, uniformly over a class of shapes. The networks for $X_\mu$ in place of $T_\mu$ give the eigenvalues.}
\label{fig:overview}
\end{figure}

The main difficulty is that $\Kst_{\partial\Omega}$ acts on a function space on $\partial\Omega$, which changes with the shape. To overcome this difficulty, we describe $\partial\Omega$ by a $2\pi$-periodic function $\mu$ and transform $\Kst_{\partial\Omega}$ to an operator $T_\mu$ on a fixed space of $2\pi$-periodic distributions. It is known that the layer potentials depend analytically or holomorphically on the parametrization after such a pull-back \cite{DallaRiva:2022:SAS,Dolz:2024:PSH,Henriquez:2021:SHC}. Holomorphy leads to algebraic convergence rates of neural networks \cite{Herrmann:2024:NSO}, which were applied to the solutions of partial differential equations and boundary integral equations as functions of the shape \cite{Harbrecht:2026:NSO}. These results concern the maps from a shape to the solution of a given problem. In the present work, the output of the networks is the operator itself, so that the error bounds are uniform over all input functions of the operator and carry over to its eigenvalues and its resolvent. More precisely, we consider the DeepONet and the FNO
\begin{align*}
T_\mu^{\rm D}[u](t)&=\sum_{0<|m|,|k|\le n}\Big|\frac mk\Big|^{1/2}\,\mathbf g[\mu]_{mk}\,\hat u_k\,e^{imt},\\
T_\mu^{\rm F}[u](t)&=\sum_{0<|k|\le n}\hat u_k\bigg(\mathbf h_k[\mu](t)-\frac1{2\pi}\int_0^{2\pi}\mathbf h_k[\mu](s)\,ds\bigg),
\end{align*}
where $\mathbf g$ is a neural network that maps the Fourier coefficients $\hat\mu_l$, $|l|\le L$, to a matrix, and $\mathbf h=(\mathbf h_k)_{0<|k|\le n}$ consists of Fourier layers whose input is the function $\mu$ itself. Both operators are linear in $u$ by construction. Figure \ref{fig:overview} shows an overview of our approach, where the two networks are drawn as in common schematics of neural operators, see for example \cite{Ling:2026:PPD}.

\begin{table}[t]
\centering
\setlength{\abovecaptionskip}{0pt}
\setlength{\belowcaptionskip}{7pt}
\renewcommand{\arraystretch}{1.35}
\caption{Results for the two networks. The bounds in the last two rows hold up to constant factors.}
\label{tab:overview}
\setlength{\tabcolsep}{5pt}
\begin{tabular}{|c|c|c|c|}
\hline
 & DeepONet & FNO & reference\\ \hline
input & $\hat\mu_l$, $|l|\le L$ & function $\mu$ & Section \ref*{sec:net}\\ \hline
output & matrix $\mathbf g[\mu]$ & functions $\mathbf h_k[\mu]$ & Section \ref*{sec:net}\\ \hline
approximable families & \multicolumn{2}{c|}{compact operators, continuous in $\mu$} & Theorem \ref*{thm:char}\\ \hline
NP operator & \multicolumn{2}{c|}{uniform approximation in the operator norm} & Theorems \ref*{thm:main}, \ref*{thm:mainfno}\\ \hline
eigenvalues & \multicolumn{2}{c|}{uniform approximation of all eigenvalues} & Theorem \ref*{thm:eig}\\ \hline
transmission problems & \multicolumn{2}{c|}{uniform approximation of the resolvent} & Corollary \ref*{cor:res}\\ \hline
size for the error $n^{-(1+\beta)}$ & $n^2\,(\ln n)^2$ neurons & width $n\,(\ln n)^2$ & Theorem \ref*{thm:size}\\ \hline
lower bound & $n^{-(1+\beta)}+L^{-(1+\beta)}$ & $n^{-(1+\beta)}$ & Proposition \ref*{prop:lower}\\ \hline
\end{tabular}
\end{table}

Our main contributions are as follows. First, we characterize the families of operators that can be approximated by $T_\mu^{\rm D}$ and $T_\mu^{\rm F}$ in the operator norm. For $\mu$ in a compact set of trigonometric polynomials, they are in both cases exactly the families of compact operators that depend continuously on $\mu$ (Theorem \ref{thm:char}). Second, we show that the NP operator is approximated by DeepONets and FNOs uniformly over a class of shapes. By symmetrizing $T_\mu$, we also obtain the uniform approximation of all its eigenvalues by both networks (Theorem \ref{thm:eig}). The resolvent of $T_\mu$ is approximated uniformly as well, so that one network gives approximate solutions of the transmission problems for all shapes in the class, for a compact set of conductivities and for all bounded data (Corollary \ref{cor:res}). Finally, we determine the convergence rate. The kernel of $T_\mu$ is given by the logarithmic derivative of $\frac{\mu(s)-\mu(t)}{e^{is}-e^{it}}$, which depends linearly on $\mu$. This structure leads to the rate $n^{-(1+\beta)}$ for both networks together with a bound on their size (Theorem \ref{thm:size}), and a lower bound of the same order shows that the rate is optimal (Proposition \ref{prop:lower}). These results are collected in Table \ref{tab:overview}. We summarize the main result for the NP operator in the following theorem, where $\|\cdot\|$ is the operator norm on the fixed space and $H^{\frac52+\beta}$ is the Sobolev space of $2\pi$-periodic functions. The admissible parametrizations are defined in Section \ref{sec:pull}.

\begin{theorem}\label{thm:intro}
Let $\beta>0$, and let $\mathcal F$ be a set of admissible parametrizations that is compact in $C^2$ and bounded in $H^{\frac52+\beta}$. There is a constant $C>0$ such that, for every integer $n\ge2$, there exist a DeepONet with $L=n$ and an FNO, both with the activation function $\tanh$, such that
$$
\sup_{\mu\in\mathcal F}\|T_\mu-T_\mu^{\rm D}\|\le C\,n^{-(1+\beta)}\qquad\mbox{and}\qquad\sup_{\mu\in\mathcal F}\|T_\mu-T_\mu^{\rm F}\|\le C\,n^{-(1+\beta)},
$$
where the DeepONet has one hidden layer of at most $C\,n^2\,(\ln n)^2$ neurons and the FNO has two Fourier layers of width at most $C\,n\,(\ln n)^2$. The exponent $1+\beta$ is optimal, that is, there are such a set $\mathcal F$ and a constant $c>0$ with
$$
\sup_{\mu\in\mathcal F}\|T_\mu-T_\mu^{\rm D}\|\ge c\,n^{-(1+\beta)}\qquad\mbox{and}\qquad\sup_{\mu\in\mathcal F}\|T_\mu-T_\mu^{\rm F}\|\ge c\,n^{-(1+\beta)}
$$
for all $n\in\N$, all DeepONets and all FNOs.
\end{theorem}

Theorem \ref{thm:intro} follows from Theorem \ref{thm:size} and Proposition \ref{prop:lower}. For general activation functions, both networks approximate $T_\mu$ uniformly by Theorems \ref{thm:main} and \ref{thm:mainfno}. It is noteworthy that the rate does not deteriorate as the number of Fourier coefficients in the input increases. In place of holomorphy, the proof uses the explicit kernel of $T_\mu$, which is at each point a fixed function of two complex numbers that depend linearly on $\mu$. The lower bound is caused by the truncation of the operators to the frequencies $|k|\le n$. Hence, it holds regardless of the width and the depth of the networks, but it is not a lower bound in terms of the number of parameters.

In the numerical experiments, we separate the error of the truncation from the error of the training on $1000$ shapes that are not used in the training. The errors of both networks in the operator norm are close to those of the finite sections of $T_\mu$ for small $n$, whereas the error of the training dominates for larger $n$. The error of the training is much smaller for a branch net whose parameters are shared as in the proof of Theorem \ref{thm:size} and which is trained by a second order method. We also observe that the choice of the loss function affects the error in the operator norm. Compared with a loss given by the Hilbert--Schmidt norm, the usual $L^2$ loss leads to a smaller $L^2$ error but to a larger median error in the operator norm. The median error is also larger if the operator norm itself is used as the loss.

The rest of this paper is organized as follows. Section \ref{sec:pre} reviews the layer potentials and the universal approximation theorem. In Section \ref{sec:pull}, we transform the NP operator to a fixed space and show its continuity with respect to the shape. Section \ref{sec:net} introduces the DeepONet and the FNO and presents the characterization in Theorem \ref{thm:char}. In Section \ref{sec:geo}, we prove the approximation theorems for the NP operator and its eigenvalues. Section \ref{sec:rate} presents the sharp convergence rates and the bound on the size of the networks. Numerical results are provided in Section \ref{sec:num}, and Section \ref{sec:con} concludes the paper. The proofs of Proposition \ref{prop:cont} and Lemma \ref{lem:fno} are given in the appendices.

\section{Preliminaries}\label{sec:pre}
\subsection{Layer potentials and the Neumann--Poincar\'e operator}
Let $\Omega$ be a bounded and simply connected domain in $\R^2$ with $C^{1,\alpha}$ boundary for some $\alpha>0$. We identify $\R^2$ with $\C$. For a density function $\varphi\in L^2(\partial\Omega)$, we define the single-layer potential
$$
\mathcal S_{\partial\Omega}[\varphi](x)=\frac1{2\pi}\int_{\partial\Omega}\ln|x-y|\,\varphi(y)\,|dy|,\qquad x\in\R^2,
$$
and the Neumann--Poincar\'e (NP) operators
\begin{align*}
\mathcal K_{\partial\Omega}[\varphi](x)&=\frac1{2\pi}\int_{\partial\Omega}\frac{(y-x)\cdot\nu(y)}{|x-y|^2}\,\varphi(y)\,|dy|,\qquad x\in\partial\Omega,\\
\Kst_{\partial\Omega}[\varphi](x)&=\frac1{2\pi}\int_{\partial\Omega}\frac{(x-y)\cdot\nu(x)}{|x-y|^2}\,\varphi(y)\,|dy|,\qquad x\in\partial\Omega.
\end{align*}
Here, $\nu$ is the outward unit normal vector on $\partial\Omega$ and $|dy|$ is the arc length element.

We denote by $\langle\varphi,f\rangle$ the duality pairing between $\varphi\in H^{-1/2}(\partial\Omega)$ and $f\in H^{1/2}(\partial\Omega)$ that extends $\int_{\partial\Omega}\varphi\,\overline f\,|dy|$. The operators $\mathcal S_{\partial\Omega}:H^{-1/2}(\partial\Omega)\to H^{1/2}(\partial\Omega)$, $\mathcal K_{\partial\Omega}:H^{1/2}(\partial\Omega)\to H^{1/2}(\partial\Omega)$ and $\Kst_{\partial\Omega}:H^{-1/2}(\partial\Omega)\to H^{-1/2}(\partial\Omega)$ are bounded \cite{Kang:2016:SPN}, and
$$
\langle\Kst_{\partial\Omega}[\varphi],f\rangle=\langle\varphi,\mathcal K_{\partial\Omega}[f]\rangle.
$$

Let $H^{-1/2}_0(\partial\Omega)$ denote the space of $\varphi\in H^{-1/2}(\partial\Omega)$ with $\langle\varphi,1\rangle=0$. Since $\mathcal K_{\partial\Omega}[1]=\frac12$, we have $\langle\Kst_{\partial\Omega}[\varphi],1\rangle=\frac12\,\langle\varphi,1\rangle$, so that $\Kst_{\partial\Omega}$ maps $H^{-1/2}_0(\partial\Omega)$ into itself.

The sesquilinear form
\begin{equation}\label{eq:Hstar}
\langle\varphi,\psi\rangle_{\mathcal H^*}=-\langle\varphi,\mathcal S_{\partial\Omega}[\psi]\rangle
\end{equation}
is an inner product on $H^{-1/2}_0(\partial\Omega)$, and its norm $\|\cdot\|_{\mathcal H^*}$ is equivalent to the norm of $H^{-1/2}(\partial\Omega)$ \cite{Kang:2016:SPN}. As in \cite{Ando:2018:ENP}, we denote by $\mathcal H^*_0(\partial\Omega)$ the space $H^{-1/2}_0(\partial\Omega)$ equipped with this inner product.

The NP operators satisfy Plemelj's symmetrization principle \cite{Ammari:2009:LPT}
$$
\mathcal S_{\partial\Omega}\Kst_{\partial\Omega}=\mathcal K_{\partial\Omega}\mathcal S_{\partial\Omega}.
$$
Hence,
\begin{equation}\label{eq:selfadj}
\langle\Kst_{\partial\Omega}[\varphi],\psi\rangle_{\mathcal H^*}=-\langle\varphi,\mathcal K_{\partial\Omega}\mathcal S_{\partial\Omega}[\psi]\rangle=-\langle\varphi,\mathcal S_{\partial\Omega}\Kst_{\partial\Omega}[\psi]\rangle=\langle\varphi,\Kst_{\partial\Omega}[\psi]\rangle_{\mathcal H^*},
\end{equation}
that is, $\Kst_{\partial\Omega}$ is self-adjoint on $\mathcal H^*_0(\partial\Omega)$.

\subsection{Universal approximation theorem}\label{sec:uat}

Let $\sigma:\R\to\R$ be a continuous non-polynomial function, $\mathcal J\subset\R^d$ be compact and $f:\mathcal J\to\C^q$ be continuous. By the universal approximation theorem \cite{Leshno:1993:MFN} for the real and imaginary parts of the components of $f$, for any $\epsilon>0$, there exist $p\in\N$, $a_j\in\C^q$, $\xi_j\in\R^d$ and $\theta_j\in\R$, $1\le j\le p$, such that
\begin{equation}\label{eq:Leshno}
\max_{\mathbf x\in\mathcal J}\,\bigg|f(\mathbf x)-\sum_{j=1}^pa_j\,\sigma(\xi_j\cdot\mathbf x+\theta_j)\bigg|<\epsilon,
\end{equation}
where $|\cdot|$ is the Euclidean norm on $\C^q$.

\section{Pull-back of the NP operator to a fixed space}\label{sec:pull}
The NP operators of two different shapes act on different spaces, so that their difference is not defined. In this section, we transform them to operators on a fixed space that depend continuously on the shape in the operator norm. Such pull-backs were used in \cite{DallaRiva:2022:SAS,Dolz:2024:PSH,Henriquez:2021:SHC} to study the dependence of layer potentials on the shape.

\subsection{Parametrization of the boundary}
We describe the boundary of a simply connected domain by a $2\pi$-periodic function $\mu:\R\to\C$ with the Fourier series
$$
\mu(t)=\sum_{l\in\Z}\hat\mu_l\,e^{ilt},\qquad\hat\mu_l=\frac1{2\pi}\int_0^{2\pi}\mu(t)\,e^{-ilt}\,dt.
$$
We denote by $C^2$ the space of $2\pi$-periodic functions that are twice differentiable with continuous second derivative, equipped with the norm
$$
\|\mu\|_{C^2}=\sum_{j=0}^2\ \sup_{t\in\R}\,|\mu^{(j)}(t)|.
$$
\begin{definition}[Admissible parametrization]
For $\mu\in C^2$, let
\begin{equation}\label{eq:gamma}
\gamma[\mu]=\inf\bigg\{\frac{|\mu(s)-\mu(t)|}{|s-t|}\,:\ s,t\in\R,\ 0<|s-t|\le\frac{3\pi}2\bigg\}.
\end{equation}
We call $\mu$ an admissible parametrization if $\gamma[\mu]>0$ and if the closed curve $\mu([0,2\pi])$ is traversed counterclockwise.
\end{definition}

By the mean value inequality, for $\mu,\tilde\mu\in C^2$,
\begin{equation}\label{eq:gammaLip}
\big|\gamma[\mu]-\gamma[\tilde\mu]\big|\le\sup_{t\in\R}|\mu'(t)-\tilde\mu'(t)|\le\|\mu-\tilde\mu\|_{C^2}.
\end{equation}

Let $\mu$ be admissible. By \eqref{eq:gamma}, we have $|\mu'|\ge\gamma[\mu]>0$, and $\mu$ is injective on $[0,2\pi)$, since for $s,t\in[0,2\pi)$ with $|s-t|>\frac{3\pi}2$ we can replace $t$ by $t+2\pi$ or $t-2\pi$ in \eqref{eq:gamma}. We denote by $\Omega_\mu$ the bounded domain enclosed by the Jordan curve $\mu([0,2\pi])$. Its outward unit normal vector is
$$
\nu(\mu(t))=-\frac{i\mu'(t)}{|\mu'(t)|}.
$$

\subsection{Pull-back operator}
\begin{definition}[Fixed space]
We denote by $H^{-1/2}_0$ the space of $2\pi$-periodic distributions
$$
u(t)=\sum_{k\neq0}\hat u_k\,e^{ikt}\qquad\mbox{with}\qquad\|u\|_{-1/2}=\langle u,u\rangle_{-1/2}^{1/2}<\infty,
$$
where
$$
\langle u,w\rangle_{-1/2}=\sum_{k\neq0}|k|^{-1}\,\hat u_k\,\overline{\hat w_k}.
$$
We denote by $\|\cdot\|$ the operator norm on $H^{-1/2}_0$. For $n\in\N$, we denote by $P_n:H^{-1/2}_0\to H^{-1/2}_0$ the orthogonal projection that keeps the Fourier modes with $0<|k|\le n$, that is,
$$
P_n[u](t)=\sum_{0<|k|\le n}\hat u_k\,e^{ikt}.
$$
\end{definition}

\begin{definition}[Pull-back]
Let $\mu$ be admissible. We define $U_\mu:H^{-1/2}_0(\partial\Omega_\mu)\to H^{-1/2}_0$ and $T_\mu:H^{-1/2}_0\to H^{-1/2}_0$ by
$$
U_\mu[\varphi](t)=\varphi(\mu(t))\,|\mu'(t)|\qquad\mbox{and}\qquad T_\mu=U_\mu\,\Kst_{\partial\Omega_\mu}\,U_\mu^{-1}.
$$
\end{definition}

Since $|dy|=|\mu'(t)|\,dt$ for $y=\mu(t)$, the Fourier coefficients of $u=U_\mu[\varphi]$ are
\begin{equation}\label{eq:Ucoef}
\hat u_k=\frac1{2\pi}\int_0^{2\pi}\varphi(\mu(t))\,|\mu'(t)|\,e^{-ikt}\,dt=\frac1{2\pi}\,\big\langle\varphi,\,e^{ik\cdot}\circ\mu^{-1}\big\rangle.
\end{equation}
The last expression defines $U_\mu[\varphi]$ for every $\varphi\in H^{-1/2}_0(\partial\Omega_\mu)$, and $\hat u_0=\frac1{2\pi}\langle\varphi,1\rangle=0$. The inverse $U_\mu^{-1}$ exists by the following lemma.

\begin{lemma}\label{lem:U}
Let $\mu$ be admissible. Then, $U_\mu:H^{-1/2}_0(\partial\Omega_\mu)\to H^{-1/2}_0$ is bounded and has a bounded inverse.
\end{lemma}

\begin{proof}
By \cite{Henriquez:2021:SHC}, $f\mapsto f\circ\mu$ is an isomorphism from $H^{1/2}(\partial\Omega_\mu)$ onto the space $H^{1/2}$ on the unit circle. Let $\varphi\in H^{-1/2}_0(\partial\Omega_\mu)$, $u=U_\mu[\varphi]$ and $v=f\circ\mu$. By \eqref{eq:Ucoef} and the density of the trigonometric polynomials,
$$
\langle\varphi,f\rangle=2\pi\sum_{k\neq0}\hat u_k\,\overline{\hat v_k}\qquad\mbox{for all }f\in H^{1/2}(\partial\Omega_\mu).
$$
We take the supremum over $f$ and obtain that $\|\varphi\|_{H^{-1/2}(\partial\Omega_\mu)}$ and $\|u\|_{-1/2}$ are equivalent. Conversely, for $u\in H^{-1/2}_0$, the right-hand side is bounded in $f$ and vanishes for $f=1$. Hence, it defines $\varphi\in H^{-1/2}_0(\partial\Omega_\mu)$ with $U_\mu[\varphi]=u$.
\end{proof}

By the formula for $\nu(\mu(s))$, we have
$$
\big(\mu(s)-\mu(t)\big)\cdot\nu(\mu(s))\,|\mu'(s)|=\mathrm{Re}\Big[i\,\overline{\mu'(s)}\,\big(\mu(s)-\mu(t)\big)\Big]=\mathrm{Im}\Big[\mu'(s)\,\overline{\big(\mu(s)-\mu(t)\big)}\Big].
$$
Hence, the change of variables $x=\mu(s)$ and $y=\mu(t)$ gives
\begin{equation}\label{eq:Tkernel}
T_\mu[u](s)=\int_0^{2\pi}\kappa_\mu(s,t)\,u(t)\,dt,\qquad\kappa_\mu(s,t)=\frac1{2\pi}\,\mathrm{Im}\bigg[\frac{\mu'(s)}{\mu(s)-\mu(t)}\bigg],
\end{equation}
where $s-t\notin2\pi\Z$ in the formula for $\kappa_\mu$. For analytic boundaries, this form of the kernel was used in \cite{Ando:2018:ENP}.

\subsection{Symmetrization}
The inner product of $\mathcal H^*_0(\partial\Omega_\mu)$ is transformed by $U_\mu$ to an inner product that depends on $\mu$. We represent it by an operator $S_\mu$ on $H^{-1/2}_0$.

\begin{definition}[Single layer in the variable $t$]
Let $\mu$ be admissible. We define $S_\mu:H^{-1/2}_0\to H^{-1/2}_0$ by the Riesz representation
\begin{equation}\label{eq:Sdef}
\langle S_\mu[u],w\rangle_{-1/2}=\big\langle U_\mu^{-1}[u],\,U_\mu^{-1}[w]\big\rangle_{\mathcal H^*}\qquad\mbox{for }u,w\in H^{-1/2}_0.
\end{equation}
\end{definition}

The norm $\|\cdot\|_{\mathcal H^*}$ is equivalent to the norm of $H^{-1/2}(\partial\Omega_\mu)$. Hence, by Lemma \ref{lem:U}, the right-hand side of \eqref{eq:Sdef} is a bounded sesquilinear form on $H^{-1/2}_0$, so that $S_\mu$ is well defined and bounded. By \eqref{eq:Hstar} and the change of variables $x=\mu(s)$ and $y=\mu(t)$, we have
\begin{equation}\label{eq:Skernel}
\langle S_\mu[u],w\rangle_{-1/2}=-\frac1{2\pi}\int_0^{2\pi}\!\!\int_0^{2\pi}\ln|\mu(s)-\mu(t)|\,u(t)\,\overline{w(s)}\,dt\,ds
\end{equation}
for $u,w\in H^{-1/2}_0\cap L^2$.

\begin{proposition}\label{prop:S}
Let $\mu$ be admissible. Then, $T_\mu$ is compact, and $S_\mu$ is self-adjoint and positive definite. Moreover, there exists a positive constant $c$ such that
$$
\langle S_\mu[u],u\rangle_{-1/2}\ge c\,\|u\|_{-1/2}^2\qquad\mbox{for all }u\in H^{-1/2}_0.
$$
\end{proposition}
\begin{proof}
Since $\partial\Omega_\mu$ is of class $C^2$, $\Kst_{\partial\Omega_\mu}$ is compact on $H^{-1/2}_0(\partial\Omega_\mu)$ \cite{Henriquez:2021:SHC,Kang:2016:SPN}. By Lemma \ref{lem:U}, $T_\mu=U_\mu\Kst_{\partial\Omega_\mu}U_\mu^{-1}$ is compact.

By \eqref{eq:Sdef}, $\langle S_\mu[u],w\rangle_{-1/2}=\overline{\langle S_\mu[w],u\rangle_{-1/2}}$ for $u,w\in H^{-1/2}_0$, that is, $S_\mu$ is self-adjoint. By Lemma \ref{lem:U} and the equivalence of the norms, there is a positive constant $c$ such that
\[
\langle S_\mu[u],u\rangle_{-1/2}=\big\|U_\mu^{-1}[u]\big\|_{\mathcal H^*}^2\ge c\,\|u\|_{-1/2}^2.\qedhere
\]
\end{proof}

By Proposition \ref{prop:S}, $S_\mu$ has a positive self-adjoint square root $S_\mu^{1/2}$ with a bounded inverse $S_\mu^{-1/2}$. As in \cite{Khavinson:2007:PVP}, we use the square root of the single-layer potential to transform the NP operator to a self-adjoint operator.

\begin{proposition}\label{prop:sym}
Let $\mu$ be admissible, and let $X_\mu:H^{-1/2}_0\to H^{-1/2}_0$ be given by
$$
X_\mu=S_\mu^{1/2}\,T_\mu\,S_\mu^{-1/2}.
$$
Then, $X_\mu$ is compact and self-adjoint, and it has the same eigenvalues as $\Kst_{\partial\Omega_\mu}:\mathcal H^*_0(\partial\Omega_\mu)\to\mathcal H^*_0(\partial\Omega_\mu)$, including their multiplicities.
\end{proposition}

\begin{proof}
For $\varphi\in\mathcal H^*_0(\partial\Omega_\mu)$, \eqref{eq:Sdef} gives
\begin{align*}
\big\|S_\mu^{1/2}\big[U_\mu[\varphi]\big]\big\|_{-1/2}^2&=\Big\langle S_\mu^{1/2}\big[U_\mu[\varphi]\big],\,S_\mu^{1/2}\big[U_\mu[\varphi]\big]\Big\rangle_{-1/2}\\
&=\Big\langle S_\mu\big[U_\mu[\varphi]\big],\,U_\mu[\varphi]\Big\rangle_{-1/2}=\langle\varphi,\varphi\rangle_{\mathcal H^*}.
\end{align*}
Since $U_\mu$ and $S_\mu^{1/2}$ are onto, $S_\mu^{1/2}U_\mu:\mathcal H^*_0(\partial\Omega_\mu)\to H^{-1/2}_0$ is unitary, that is, its inverse is equal to its adjoint. Moreover, the definition of $T_\mu$ gives
$$
X_\mu=S_\mu^{1/2}\,T_\mu\,S_\mu^{-1/2}=\big(S_\mu^{1/2}U_\mu\big)\,\Kst_{\partial\Omega_\mu}\,\big(S_\mu^{1/2}U_\mu\big)^{-1}.
$$
Hence, $X_\mu$ is unitarily equivalent to $\Kst_{\partial\Omega_\mu}$ on $\mathcal H^*_0(\partial\Omega_\mu)$, which is self-adjoint by \eqref{eq:selfadj}. The operator $X_\mu$ is compact by Proposition \ref{prop:S}, and the claim follows.
\end{proof}

We use $T_\mu$ to approximate the operator $\Kst_{\partial\Omega_\mu}=U_\mu^{-1}\,T_\mu\,U_\mu$ itself, and $X_\mu$ to approximate its eigenvalues in Section \ref{sec:eig}. The operators $T_\mu$ and $X_\mu$ depend on the parametrization of $\partial\Omega_\mu$, whereas their eigenvalues depend only on the domain $\Omega_\mu$.

\subsection{Continuity with respect to the shape}
For $T_\mu$ and $S_\mu$, the following continuity is a consequence of the shape holomorphy of layer potentials in \cite{Henriquez:2021:SHC}.

\begin{proposition}\label{prop:cont}
Let $\mathcal F$ be a compact set of admissible parametrizations in $C^2$. There is a constant $C>0$ such that
$$
\|T_\mu-T_{\tilde\mu}\|+\|S_\mu-S_{\tilde\mu}\|+\|X_\mu-X_{\tilde\mu}\|\le C\,\|\mu-\tilde\mu\|_{C^2}\qquad\mbox{for all }\mu,\tilde\mu\in\mathcal F.
$$
\end{proposition}

The proof is given in Appendix \ref{app:cont}.

\section{DeepONet and FNO in the pull-back framework}\label{sec:net}
\begin{figure}[t]
\centering
\includegraphics{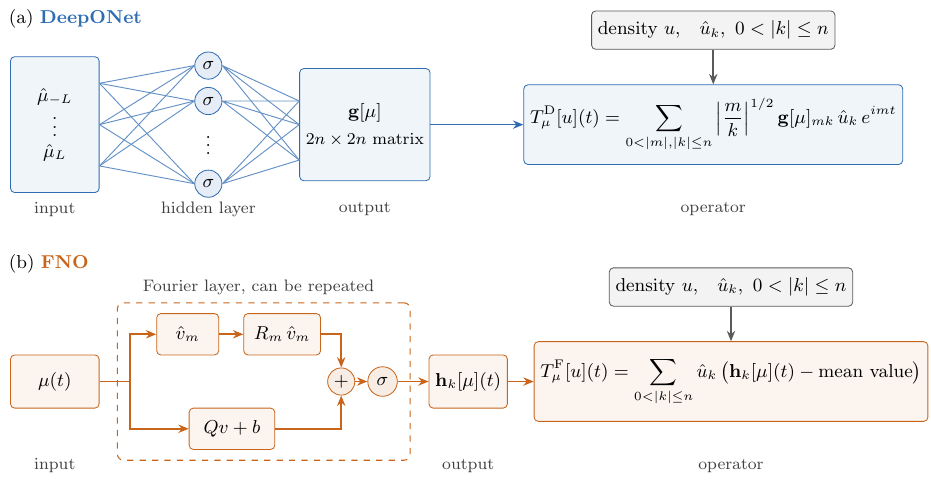}
\caption{The two networks. (a) The DeepONet maps the Fourier coefficients of $\mu$ to the matrix of an operator. (b) The FNO maps the function $\mu$ to the images of the functions $e^{ikt}$. Here, $v$ is the input of the Fourier layer, and $\hat v_m$ are its Fourier coefficients.}
\label{fig:nets}
\end{figure}

In this section, we define a DeepONet and an FNO whose outputs are operators on the fixed space $H^{-1/2}_0$, as shown in Figure \ref{fig:nets}. The Fourier layer in this figure is drawn as in \cite{Li:2021:FNO}. We then characterize the families of operators that can be approximated by these networks in the operator norm.

\subsection{Pulled-back DeepONet}
Let $\sigma$ be a continuous non-polynomial function as in Section \ref{sec:uat}, and let $L,n\in\N$. For a $2\pi$-periodic function $\mu$, let
\begin{equation}\label{eq:muL}
\mu_L(t)=\sum_{|l|\le L}\hat\mu_l\,e^{ilt}
\end{equation}
be the truncation of its Fourier series. It is determined by the vector
$$
\mathbf x=(\hat\mu_{-L},\dots,\hat\mu_L)\in\C^{2L+1},
$$
which is the input of the network. The coefficients of a trigonometric series of the boundary were also used as the input of a network in \cite{Meng:2024:SPD}. We identify $\C^{2L+1}$ with $\R^{4L+2}$.

\begin{definition}[Branch net]
We call a map $\mathbf g$ of the form
\begin{equation}\label{eq:branch}
\mathbf g[\mu]=\sum_{j=1}^pc_j\,\sigma(\xi_j\cdot\mathbf x+\theta_j),\qquad c_j\in\C^{2n\times2n},\quad\xi_j\in\R^{4L+2},\quad\theta_j\in\R,
\end{equation}
a branch net, where the rows and columns of the matrix $\mathbf g[\mu]$ are indexed by $0<|m|,|k|\le n$.
\end{definition}

\begin{definition}[Pulled-back DeepONet]
For a branch net $\mathbf g$, we define $T_\mu^{\rm D}:H^{-1/2}_0\to H^{-1/2}_0$ by
\begin{equation}\label{eq:TD}
T_\mu^{\rm D}[u](t)=\sum_{0<|m|,|k|\le n}\Big|\frac mk\Big|^{1/2}\,\mathbf g[\mu]_{mk}\,\hat u_k\,e^{imt}.
\end{equation}
\end{definition}

Here, the branch net is combined with the fixed trunk functions $e^{imt}$. DeepONets with fixed trunk functions were also considered in \cite{Ling:2026:PPD,Lu:2022:CFC}. Since $\mathbf g[\mu]$ depends only on the coefficients of $\mu_L$, we have
\begin{equation}\label{eq:TDmuL}
\mathbf g[\mu]=\mathbf g[\mu_L]\qquad\mbox{and}\qquad T_\mu^{\rm D}=T_{\mu_L}^{\rm D}.
\end{equation}

By \eqref{eq:TD}, we have $T_\mu^{\rm D}=P_nT_\mu^{\rm D}P_n$, and $\mathbf g[\mu]$ is the matrix of $T_\mu^{\rm D}$ with respect to the orthonormal basis $\{|k|^{1/2}e^{ik\cdot}\}_{0<|k|\le n}$ of $P_n[H^{-1/2}_0]$. Hence,
$$
\|T_\mu^{\rm D}\|=\|\mathbf g[\mu]\|,
$$
where $\|\cdot\|$ on $\C^{2n\times2n}$ denotes the spectral norm. In the same way, the norm of any operator $T=P_nTP_n$ is equal to the spectral norm of its matrix.

\subsection{Pulled-back FNO}
In the pulled-back FNO, the input is the function $\mu$ itself, and only the density is truncated. An FNO is composed of Fourier layers
\begin{equation}\label{eq:layer}
v\mapsto\sigma\bigg(Qv(t)+b(t)+\sum_{|m|\le M}R_m\,\hat v_m\,e^{imt}\bigg)
\end{equation}
and a pointwise linear projection \cite{Kovachki:2021:UAE,Li:2021:FNO}. Here, $v$ is a continuous $2\pi$-periodic real vector-valued function with the Fourier coefficients $\hat v_m$, $Q$ is a real matrix, $b$ is a continuous $2\pi$-periodic real vector-valued function, and $M\in\N$. The complex matrices $R_m$ satisfy $R_{-m}=\overline{R_m}$, so that the sum in \eqref{eq:layer} is real-valued. The function $\sigma$ is as in Section \ref{sec:uat} and acts on each component. We identify $\C$ with $\R^2$ for the input and the output. The largest number of components of the functions after the Fourier layers is called the width of the FNO.

\begin{definition}[Pulled-back FNO]
Let $n\in\N$, and let $\mathbf h=(\mathbf h_k)_{0<|k|\le n}$ be an FNO that maps continuous $2\pi$-periodic $\C$-valued functions to continuous $2\pi$-periodic $\C^{2n}$-valued functions. We define $T_\mu^{\rm F}:H^{-1/2}_0\to H^{-1/2}_0$ by
\begin{equation}\label{eq:TF}
T_\mu^{\rm F}[u](t)=\sum_{0<|k|\le n}\hat u_k\bigg(\mathbf h_k[\mu](t)-\frac1{2\pi}\int_0^{2\pi}\mathbf h_k[\mu](s)\,ds\bigg).
\end{equation}
\end{definition}

The mean value is subtracted so that $T_\mu^{\rm F}$ maps into $H^{-1/2}_0$. By Parseval's identity, the function in the parentheses is bounded by $\sup_{t\in\R}|\mathbf h_k[\mu](t)|$ in the norm of $H^{-1/2}_0$. Since $\sum_{0<|k|\le n}|k|=n(n+1)$, the Cauchy--Schwarz inequality gives
\begin{equation}\label{eq:TFnorm}
\|T_\mu^{\rm F}\|\le\sqrt{n(n+1)}\ \max_{0<|k|\le n}\,\sup_{t\in\R}\,|\mathbf h_k[\mu](t)|.
\end{equation}
Since $\sigma$ is uniformly continuous on bounded sets, an FNO is a continuous map with respect to the supremum norm. The operator $T_\mu^{\rm F}$ is linear in $\mathbf h$, and thus it depends continuously on $\mu$ in the operator norm by \eqref{eq:TFnorm}.

\begin{lemma}\label{lem:fno}
Let $\mathcal F_L$ be a compact set of trigonometric polynomials of degree at most $L$, and let $T_\mu^{\rm D}$ be given by \eqref{eq:TD} with a branch net $\mathbf g$. For any $\epsilon>0$, there exists an FNO $\mathbf h$ with one Fourier layer such that
$$
\|T_\mu^{\rm F}-T_\mu^{\rm D}\|<\epsilon\qquad\mbox{for all continuous $2\pi$-periodic functions }\mu\mbox{ with }\mu_L\in\mathcal F_L,
$$
where $T_\mu^{\rm F}$ is given by \eqref{eq:TF}.
\end{lemma}

The proof is given in Appendix \ref{app:fno}. By this lemma, the approximation results for the DeepONet carry over to the FNO. Conversely, the approximation of FNOs by DeepONets was studied in \cite{Kovachki:2021:UAE}.

\subsection{Characterization of the approximable families}
The operators $T_\mu^{\rm D}$ and $T_\mu^{\rm F}$ are of finite rank and depend continuously on $\mu$. Hence, their uniform limits in the operator norm are families of compact operators that depend continuously on $\mu$. We show that the converse is also true. The following standard lemma reduces the approximation of operators to that of matrices, and we include its proof for completeness.

\begin{lemma}[Uniform finite section approximation]\label{lem:unif}
Let $\mathcal A$ be a compact set of compact operators on $H^{-1/2}_0$ in the operator norm. Then,
$$
\sup_{T\in\mathcal A}\|T-P_nTP_n\|\longrightarrow0\qquad\mbox{as }n\to\infty.
$$
\end{lemma}

\begin{proof}
Since $\mathcal A$ is a compact set of compact operators, the sets $\{T[u]:T\in\mathcal A,\ \|u\|_{-1/2}\le1\}$ and $\{T^*[u]:T\in\mathcal A,\ \|u\|_{-1/2}\le1\}$ are relatively compact. We have $\|I-P_n\|\le1$ and $(I-P_n)[y]\to0$ for each $y\in H^{-1/2}_0$, and this convergence is uniform on relatively compact sets \cite{Kato:1995:PTL}. Hence,
\[
\|T-P_nTP_n\|=\|(I-P_n)T+P_nT(I-P_n)\|\le\|(I-P_n)T\|+\|(I-P_n)T^*\|\longrightarrow0\qquad\mbox{as }n\to\infty,
\]
uniformly in $T\in\mathcal A$.
\end{proof}

In the following theorem, $T_\mu$ is not necessarily the pull-back of the NP operator, and we also apply it to $X_\mu$ in Section \ref{sec:eig}. As in the universal approximation theorems for nonlinear operators \cite{Chen:1995:UAN,Godeke:2025:NUO}, the problem is reduced to the approximation of a continuous function of finitely many variables.

\begin{theorem}\label{thm:char}
Let $\mathcal F_L$ be a compact set of trigonometric polynomials of degree at most $L$, and let $T_\mu:H^{-1/2}_0\to H^{-1/2}_0$, $\mu\in\mathcal F_L$, be any family of bounded linear operators. Then, the operators $T_\mu$ are compact and depend continuously on $\mu\in\mathcal F_L$ in the operator norm if and only if, for any $\epsilon>0$, there exist $n\in\N$ and a branch net $\mathbf g$ such that
$$
\sup_{\mu\in\mathcal F_L}\|T_\mu-T_\mu^{\rm D}\|<\epsilon,
$$
where $T_\mu^{\rm D}$ is given by \eqref{eq:TD}.
The same equivalence holds with an FNO $\mathbf h$ and the operator $T_\mu^{\rm F}$ in \eqref{eq:TF} in place of $\mathbf g$ and $T_\mu^{\rm D}$.
\end{theorem}
\begin{proof}
Suppose that the operators $T_\mu$ are compact and depend continuously on $\mu\in\mathcal F_L$. Then, $\{T_\mu:\mu\in\mathcal F_L\}$ is a compact set of compact operators, and Lemma \ref{lem:unif} gives $n$ with
$$
\sup_{\mu\in\mathcal F_L}\|T_\mu-P_nT_\mu P_n\|<\frac\epsilon2.
$$
Let $\Phi[\mu]$ be the matrix of $P_nT_\mu P_n$ with respect to the basis $\{|k|^{1/2}e^{ik\cdot}\}_{0<|k|\le n}$. Since $\|\Phi[\mu]-\Phi[\tilde\mu]\|\le\|T_\mu-T_{\tilde\mu}\|$ for $\mu,\tilde\mu\in\mathcal F_L$, $\Phi$ is a continuous function of the vector $\mathbf x$ of the Fourier coefficients of $\mu$ on a compact subset of $\R^{4L+2}$. By \eqref{eq:Leshno} with $\C^{2n\times2n}$ in place of $\C^q$, there is a branch net $\mathbf g$ with
$$
\sup_{\mu\in\mathcal F_L}\|\Phi[\mu]-\mathbf g[\mu]\|\le\sup_{\mu\in\mathcal F_L}\bigg(\sum_{0<|m|,|k|\le n}\big|\Phi[\mu]_{mk}-\mathbf g[\mu]_{mk}\big|^2\bigg)^{1/2}<\frac\epsilon2.
$$
Since $\Phi[\mu]-\mathbf g[\mu]$ is the matrix of $P_nT_\mu P_n-T_\mu^{\rm D}$, we obtain
$$
\sup_{\mu\in\mathcal F_L}\|T_\mu-T_\mu^{\rm D}\|\le\sup_{\mu\in\mathcal F_L}\|T_\mu-P_nT_\mu P_n\|+\sup_{\mu\in\mathcal F_L}\|\Phi[\mu]-\mathbf g[\mu]\|<\epsilon.
$$
By Lemma \ref{lem:fno}, there is an FNO $\mathbf h$ such that $\|T_\mu^{\rm F}-T_\mu^{\rm D}\|$ is arbitrarily small, uniformly in $\mu\in\mathcal F_L$. Hence, this estimate also holds for $T_\mu^{\rm F}$ in place of $T_\mu^{\rm D}$.

Conversely, suppose that such $n$ and $\mathbf g$ exist for any $\epsilon>0$. The operator $T_\mu^{\rm D}$ is of finite rank. Since $\sigma$ is continuous, $\mathbf g[\mu]$ is a continuous function of the Fourier coefficients of $\mu$, and
$$
\|T_\mu^{\rm D}-T_{\tilde\mu}^{\rm D}\|=\|\mathbf g[\mu]-\mathbf g[\tilde\mu]\|\qquad\mbox{for }\mu,\tilde\mu\in\mathcal F_L.
$$
Hence, $\mu\mapsto T_\mu^{\rm D}$ is continuous. For FNOs in place of branch nets, $T_\mu^{\rm F}$ is also of finite rank and depends continuously on $\mu$ by \eqref{eq:TFnorm}. Therefore, $T_\mu$ is compact as a limit of finite rank operators in the operator norm, and $\mu\mapsto T_\mu$ is continuous as a uniform limit of continuous maps.
\end{proof}

The compactness is necessary since the operators $T_\mu^{\rm D}$ and $T_\mu^{\rm F}$ are of finite rank. This obstruction to the approximation in the operator norm was also observed in \cite{deFeo:2026:UAN}.

The branch net \eqref{eq:branch} has one hidden layer. For $\sigma=\tanh$, Theorem \ref{thm:char} also holds for branch nets with more hidden layers, and so do Theorems \ref{thm:main} and \ref{thm:eig} below. Indeed, since $\eta^{-1}\sigma(\eta y)\to y$ as $\eta\to0$ uniformly for bounded $y\in\R$ \cite{DeRyck:2021:AFT}, we have
$$
\sum_{j=1}^p\eta^{-1}c_j\,\sigma\big(\eta\,\sigma(\xi_j\cdot\mathbf x+\theta_j)\big)\longrightarrow\mathbf g[\mu]\qquad\mbox{as }\eta\to0
$$
uniformly in $\mu\in\mathcal F_L$, where the left-hand side has two hidden layers. This step can be repeated, and networks with more hidden layers are also continuous in $\mathbf x$. In the same way, the Fourier layer $v\mapsto\sigma(\eta\,v)$ can be added to an FNO if its projection is multiplied by $\eta^{-1}$. Hence, Theorems \ref{thm:char}, \ref{thm:mainfno} and \ref{thm:eig} also hold for FNOs with more Fourier layers.

If the operators $T_\mu$ are Hilbert--Schmidt and depend continuously on $\mu$ in the Hilbert--Schmidt norm, the sufficiency in Theorem \ref{thm:char} for the DeepONet can also be derived from \cite{Herrmann:2024:NSO}.

\begin{remark}
The proof of Theorem \ref{thm:char} for the DeepONet is not restricted to planar shapes. Let $\mathcal J\subset\R^d$ be compact, and let $T_{\mathbf x}$, $\mathbf x\in\mathcal J$, be bounded linear operators on a Hilbert space with an orthonormal basis $\{e_k\}_{k\in\N}$. Then, the operators $T_{\mathbf x}$ are compact and depend continuously on $\mathbf x\in\mathcal J$ in the operator norm if and only if, for any $\epsilon>0$, there exist $n\in\N$ and a neural network $\mathbf g:\R^d\to\C^{n\times n}$ with one hidden layer such that
$$
\sup_{\mathbf x\in\mathcal J}\,\bigg\|\,T_{\mathbf x}-\sum_{m,k=1}^n\mathbf g(\mathbf x)_{mk}\,\langle\,\cdot\,,e_k\rangle\,e_m\bigg\|<\epsilon.
$$
In particular, it applies to boundary integral operators in three dimensions that are transformed to a fixed surface, if they are compact and depend continuously on finitely many parameters of the shape.
\end{remark}

\section{Approximation of the NP operator and its eigenvalues}\label{sec:geo}
We now apply Theorem \ref{thm:char} to the NP operator. Since the input of the DeepONet consists of finitely many Fourier coefficients, we first estimate the truncation of the parametrization. The error of the DeepONet is then bounded by the sum of the errors of the truncated input, the truncated output and the branch net, as in the decomposition of the error in \cite{Lanthaler:2022:EED}.

\subsection{Classes of shapes}\label{sec:classes}
For $\beta>0$, we denote by $H^{\frac52+\beta}$ the Sobolev space of $2\pi$-periodic functions with the norm
$$
\|\mu\|_{H^{\frac52+\beta}}=\bigg[\sum_{l\in\Z}(1+l^2)^{\frac52+\beta}\,|\hat\mu_l|^2\bigg]^{1/2}.
$$
By the Cauchy--Schwarz inequality, $\|\mu\|_{C^2}\le C\,\|\mu\|_{H^{\frac52+\beta}}$ with a constant $C$ that depends only on $\beta$, and thus $H^{\frac52+\beta}\subset C^2$.

\begin{lemma}[Encoder]
Let $\beta>0$ and $\mu\in H^{\frac52+\beta}$. For $L\in\N$, the truncation $\mu_L$ in \eqref{eq:muL} satisfies
\begin{equation}\label{eq:encoder}
\|\mu-\mu_L\|_{C^2}\le\frac3{\sqrt\beta}\,L^{-\beta}\,\|\mu\|_{H^{\frac52+\beta}}.
\end{equation}
\end{lemma}

\begin{proof}
For $|l|\ge1$, we have $1+|l|+l^2\le3l^2$ and $(1+l^2)^{-\frac52-\beta}\le|l|^{-5-2\beta}$. Hence, by the Cauchy--Schwarz inequality,
\begin{align*}
\|\mu-\mu_L\|_{C^2}&\le3\sum_{|l|>L}l^2\,|\hat\mu_l|\le3\bigg(\sum_{|l|>L}|l|^{-1-2\beta}\bigg)^{1/2}\|\mu\|_{H^{\frac52+\beta}}\\
&\le3\bigg(2\int_L^\infty\zeta^{-1-2\beta}\,d\zeta\bigg)^{1/2}\|\mu\|_{H^{\frac52+\beta}}=\frac3{\sqrt\beta}\,L^{-\beta}\,\|\mu\|_{H^{\frac52+\beta}}.\qedhere
\end{align*}
\end{proof}

Let $\mu\in C^2$ with $\gamma[\mu]>0$. Then, $\mu([0,2\pi])$ is a Jordan curve. By Green's formula, the quantity
\begin{equation}\label{eq:area}
\frac12\,\mathrm{Im}\bigg[\int_0^{2\pi}\overline{\mu(t)}\,\mu'(t)\,dt\bigg]
\end{equation}
is the area enclosed by $\mu([0,2\pi])$ if the curve is traversed counterclockwise, and the negative of the area otherwise. In particular, \eqref{eq:area} does not vanish, and $\mu$ is admissible if and only if \eqref{eq:area} is positive.

In the main theorems, $\mathcal F$ is a set of admissible parametrizations that is compact in $C^2$ and bounded in $H^{\frac52+\beta}$. For example, the set of all admissible $\mu$ with $\|\mu\|_{H^{\frac52+\beta}}\le C$ and $\gamma[\mu]\ge c$ has these properties for all positive constants $c$ and $C$. Indeed, the embedding $H^{\frac52+\beta}\subset C^2$ is compact by \eqref{eq:encoder}, and by Fatou's lemma, \eqref{eq:gammaLip} and the continuity of \eqref{eq:area}, limits in $C^2$ of such $\mu$ satisfy the same conditions.

\begin{lemma}\label{lem:Fstar}
Let $\beta>0$, and let $\mathcal F$ be a set of admissible parametrizations that is compact in $C^2$ and bounded in $H^{\frac52+\beta}$. Then, there exists $L_0\in\N$ such that
$$
\mathcal F^*=\mathcal F\cup\{\mu_L:\mu\in\mathcal F,\ L\ge L_0\}
$$
is a set of admissible parametrizations that is compact in $C^2$.
\end{lemma}

\begin{proof}
By \eqref{eq:gammaLip} and the compactness of $\mathcal F$, $c=\min_{\mu\in\mathcal F}\gamma[\mu]>0$. By \eqref{eq:encoder}, there is $L_0\in\N$ with $\|\mu-\mu_L\|_{C^2}\le\frac c2$ for all $\mu\in\mathcal F$ and $L\ge L_0$. For such $\mu$ and $L$, let $\mu_\tau=\mu+\tau(\mu_L-\mu)$, $0\le\tau\le1$. By \eqref{eq:gammaLip}, $\gamma[\mu_\tau]\ge\frac c2$. Since \eqref{eq:area} for $\mu_\tau$ is continuous in $\tau$, does not vanish and is positive at $\tau=0$, it is positive at $\tau=1$. Hence, $\mu_L$ is admissible.

We put $\mu_\infty=\mu$. For each $L$, $\mu\mapsto\mu_L$ is continuous on $C^2$, and by \eqref{eq:encoder}, $\mu_L\to\mu$ in $C^2$ as $L\to\infty$, uniformly in $\mu\in\mathcal F$. Hence, $(\mu,L)\mapsto\mu_L$ is continuous on the compact set $\mathcal F\times\{L_0,L_0+1,\dots,\infty\}$, and its image $\mathcal F^*$ is compact.
\end{proof}

\subsection{Approximation of the NP operator}
\begin{theorem}[Approximation of the NP operator]\label{thm:main}
Let $\beta>0$, and let $\mathcal F$ be a set of admissible parametrizations that is compact in $C^2$ and bounded in $H^{\frac52+\beta}$. For any $\epsilon>0$, there exist $n,L\in\N$ and a branch net $\mathbf g$ such that
$$
\sup_{\mu\in\mathcal F}\|T_\mu-T_\mu^{\rm D}\|<\epsilon,
$$
where $T_\mu^{\rm D}$ is given by \eqref{eq:TD}.
\end{theorem}
\begin{proof}
Let $\mathcal F^*$ be as in Lemma \ref{lem:Fstar}. By Propositions \ref{prop:S} and \ref{prop:cont}, $T_\mu$ is compact for $\mu\in\mathcal F^*$, and
$$
\|T_\mu-T_{\tilde\mu}\|\le C\,\|\mu-\tilde\mu\|_{C^2}\qquad\mbox{for }\mu,\tilde\mu\in\mathcal F^*.
$$
By \eqref{eq:encoder}, there is $L\ge L_0$ with
$$
\sup_{\mu\in\mathcal F}\|T_\mu-T_{\mu_L}\|\le C\,\sup_{\mu\in\mathcal F}\|\mu-\mu_L\|_{C^2}<\frac\epsilon2.
$$

The set $\mathcal F_L=\{\mu_L:\mu\in\mathcal F\}\subset\mathcal F^*$ is compact, since $\mu\mapsto\mu_L$ is continuous on $C^2$. Hence, $T_\mu$ is compact for $\mu\in\mathcal F_L$ and depends continuously on $\mu\in\mathcal F_L$. By Theorem \ref{thm:char}, there are $n\in\N$ and a branch net $\mathbf g$ with
$$
\sup_{\mu\in\mathcal F}\|T_{\mu_L}-T_\mu^{\rm D}\|=\sup_{\mu\in\mathcal F_L}\|T_\mu-T_\mu^{\rm D}\|<\frac\epsilon2,
$$
where we used \eqref{eq:TDmuL}. The claim follows from the triangle inequality.
\end{proof}

\begin{theorem}[Approximation of the NP operator by an FNO]\label{thm:mainfno}
Let $\beta>0$, and let $\mathcal F$ be a set of admissible parametrizations that is compact in $C^2$ and bounded in $H^{\frac52+\beta}$. For any $\epsilon>0$, there exist $n\in\N$ and an FNO $\mathbf h$ with one Fourier layer such that
$$
\sup_{\mu\in\mathcal F}\|T_\mu-T_\mu^{\rm F}\|<\epsilon,
$$
where $T_\mu^{\rm F}$ is given by \eqref{eq:TF}.
\end{theorem}
\begin{proof}
By Theorem \ref{thm:main}, there are $n$, $L$ and $\mathbf g$ with $\|T_\mu-T_\mu^{\rm D}\|<\frac\epsilon2$ for all $\mu\in\mathcal F$. By Lemma \ref{lem:fno} with $\mathcal F_L=\{\mu_L:\mu\in\mathcal F\}$, there is an FNO $\mathbf h$ with one Fourier layer such that $\|T_\mu^{\rm D}-T_\mu^{\rm F}\|<\frac\epsilon2$ for all $\mu\in\mathcal F$. The claim follows from the triangle inequality.
\end{proof}

\begin{remark}
Theorem \ref{thm:main} also bounds the error for the operators $\Kst_{\partial\Omega_\mu}$ on $\mathcal H^*_0(\partial\Omega_\mu)$ uniformly in $\mu\in\mathcal F$. Indeed, $S_\mu^{1/2}U_\mu$ is unitary by the proof of Proposition \ref{prop:sym}, so that
$$
\big\|\Kst_{\partial\Omega_\mu}-U_\mu^{-1}\,T_\mu^{\rm D}\,U_\mu\big\|_{\mathcal H^*_0(\partial\Omega_\mu)\to\mathcal H^*_0(\partial\Omega_\mu)}=\big\|S_\mu^{1/2}\,(T_\mu-T_\mu^{\rm D})\,S_\mu^{-1/2}\big\|\le\|S_\mu^{1/2}\|\,\|S_\mu^{-1/2}\|\,\|T_\mu-T_\mu^{\rm D}\|,
$$
where $\|S_\mu^{1/2}\|\,\|S_\mu^{-1/2}\|$ is bounded for $\mu\in\mathcal F$. The same holds for $T_\mu^{\rm F}$.
\end{remark}

\subsection{Approximation of the eigenvalues}\label{sec:eig}
For a compact self-adjoint operator $X$ on an infinite-dimensional Hilbert space, we enumerate its eigenvalues as $\lambda_k(X)$, $k\in\Z\setminus\{0\}$, with their multiplicities so that
$$
\lambda_{-1}(X)\le\lambda_{-2}(X)\le\cdots\le0\le\cdots\le\lambda_2(X)\le\lambda_1(X),
$$
where $\{\lambda_k(X)\}_{k>0}$ (resp.\ $\{\lambda_k(X)\}_{k<0}$) consists of the positive (resp.\ negative) eigenvalues followed by zeros. The eigenvalues of $\Kst_{\partial\Omega_\mu}$ are those on $\mathcal H^*_0(\partial\Omega_\mu)$.

When the networks are chosen for $X_\mu$ in place of $T_\mu$, we write $X_\mu^{\rm D}$ and $X_\mu^{\rm F}$ for the operators given by the right-hand sides of \eqref{eq:TD} and \eqref{eq:TF}. If $\mathbf g[\mu]$ is Hermitian, then $X_\mu^{\rm D}$ is self-adjoint. For the FNO, we use the self-adjoint part of $X_\mu^{\rm F}$.

\begin{theorem}[Approximation of the NP eigenvalues]\label{thm:eig}
Let $\beta>0$, and let $\mathcal F$ be a set of admissible parametrizations that is compact in $C^2$ and bounded in $H^{\frac52+\beta}$. For any $\epsilon>0$, there exist $n,L\in\N$, a branch net $\mathbf g$ with Hermitian values and an FNO $\mathbf h$ with one Fourier layer such that
\begin{align*}
&\sup_{\mu\in\mathcal F}\ \sup_{k\in\Z\setminus\{0\}}\ \Big|\lambda_k\big(\Kst_{\partial\Omega_\mu}\big)-\lambda_k\big(X_\mu^{\rm D}\big)\Big|<\epsilon,\\
&\sup_{\mu\in\mathcal F}\ \sup_{k\in\Z\setminus\{0\}}\ \bigg|\lambda_k\big(\Kst_{\partial\Omega_\mu}\big)-\lambda_k\Big(\frac12\big(X_\mu^{\rm F}+(X_\mu^{\rm F})^*\big)\Big)\bigg|<\epsilon.
\end{align*}
\end{theorem}
\begin{proof}
By Propositions \ref{prop:sym} and \ref{prop:cont}, the proofs of Theorems \ref{thm:main} and \ref{thm:mainfno} apply to $X_\mu$ in place of $T_\mu$. They give $n$, $L$, $\mathbf g$ and $\mathbf h$ such that
$$
\sup_{\mu\in\mathcal F}\|X_\mu-X_\mu^{\rm D}\|<\epsilon\qquad\mbox{and}\qquad\sup_{\mu\in\mathcal F}\|X_\mu-X_\mu^{\rm F}\|<\epsilon.
$$
Since $X_\mu$ is self-adjoint, we have
$$
\Big\|X_\mu-\frac12\big(X_\mu^{\rm D}+(X_\mu^{\rm D})^*\big)\Big\|\le\frac12\,\|X_\mu-X_\mu^{\rm D}\|+\frac12\,\big\|\big(X_\mu-X_\mu^{\rm D}\big)^*\big\|=\|X_\mu-X_\mu^{\rm D}\|,
$$
and the same estimate holds for $X_\mu^{\rm F}$. The matrix of $\frac12(X_\mu^{\rm D}+(X_\mu^{\rm D})^*)$ is given by the branch net \eqref{eq:branch} with $\frac12(c_j+c_j^*)$ in place of $c_j$, which has Hermitian values. Therefore, we may assume that $X_\mu^{\rm D}$ is self-adjoint.

By the min--max principle \cite{Teschl:2014:MMQ}, all compact self-adjoint operators $X$ and $\tilde X$ on $H^{-1/2}_0$ satisfy
$$
\big|\lambda_k(X)-\lambda_k(\tilde X)\big|\le\|X-\tilde X\|\qquad\mbox{for }k\in\Z\setminus\{0\}.
$$
The claim follows from Proposition \ref{prop:sym} by taking $X=X_\mu$ and $\tilde X=X_\mu^{\rm D}$ or $\tilde X=\frac12(X_\mu^{\rm F}+(X_\mu^{\rm F})^*)$.
\end{proof}

\subsection{Approximation of the resolvent}
The approximation in the operator norm also applies to the solutions of transmission problems. Let $\lambda\in\R$ with $|\lambda|>\frac12$, and let $\Omega_\mu$ have the conductivity $\frac{2\lambda+1}{2\lambda-1}$ in the background of conductivity $1$. For a harmonic function $H$ on $\R^2$, the solution of the transmission problem that converges to $H$ at infinity is $H+\mathcal S_{\partial\Omega_\mu}[\varphi]$ with \cite{Ammari:2009:LPT}
$$
\big(\lambda I-\Kst_{\partial\Omega_\mu}\big)[\varphi]=\frac{\partial H}{\partial\nu}\bigg|_{\partial\Omega_\mu},\qquad\mbox{that is,}\qquad U_\mu[\varphi]=(\lambda I-T_\mu)^{-1}\,U_\mu\bigg[\frac{\partial H}{\partial\nu}\bigg|_{\partial\Omega_\mu}\bigg].
$$
Since the eigenvalues of $\Kst_{\partial\Omega_\mu}$ on $H^{-1/2}_0(\partial\Omega_\mu)$ belong to $(-\frac12,\frac12)$ \cite{Ammari:2009:LPT}, the operator $\lambda I-T_\mu$ is invertible. Complex values of $\lambda$ occur for plasmonic nanoparticles \cite{Ammari:2017:MAP}.

\begin{corollary}[Approximation of the resolvent]\label{cor:res}
Let $\mathcal F$ be as in Theorem \ref{thm:main}, and let $\Lambda\subset\C$ be a compact set such that $\lambda I-T_\mu$ is invertible for all $\lambda\in\Lambda$ and $\mu\in\mathcal F$. For any $\epsilon>0$, there exist $n,L\in\N$ and a branch net $\mathbf g$ such that $\lambda I-T_\mu^{\rm D}$ is invertible for all $\lambda\in\Lambda$ and $\mu\in\mathcal F$, and
$$
\sup_{\mu\in\mathcal F}\ \sup_{\lambda\in\Lambda}\ \Big\|(\lambda I-T_\mu)^{-1}-\big(\lambda I-T_\mu^{\rm D}\big)^{-1}\Big\|<\epsilon.
$$
The same holds for an FNO $\mathbf h$ with one Fourier layer and $T_\mu^{\rm F}$ in place of $T_\mu^{\rm D}$.
\end{corollary}
\begin{proof}
By Proposition \ref{prop:cont} and the continuity of the inversion of operators, $(\lambda,\mu)\mapsto(\lambda I-T_\mu)^{-1}$ is continuous on the compact set $\Lambda\times\mathcal F$. Hence, $\|(\lambda I-T_\mu)^{-1}\|\le C$ on this set. Let $0<\delta\le\frac1{2C}$ with $2C^2\delta<\epsilon$. By Theorem \ref{thm:main}, there is a branch net with $\|T_\mu-T_\mu^{\rm D}\|\le\delta$ for all $\mu\in\mathcal F$. By the Neumann series, $\lambda I-T_\mu^{\rm D}$ is invertible with $\|(\lambda I-T_\mu^{\rm D})^{-1}\|\le2C$. Therefore,
$$
\Big\|(\lambda I-T_\mu)^{-1}-\big(\lambda I-T_\mu^{\rm D}\big)^{-1}\Big\|=\Big\|(\lambda I-T_\mu)^{-1}\big(T_\mu-T_\mu^{\rm D}\big)\big(\lambda I-T_\mu^{\rm D}\big)^{-1}\Big\|\le2C^2\delta<\epsilon.
$$
By Theorem \ref{thm:mainfno}, the same proof applies to $T_\mu^{\rm F}$.
\end{proof}

Hence, one network gives approximate densities for all $\lambda\in\Lambda$, all shapes in $\mathcal F$ and all $H$, where the error of $U_\mu[\varphi]$ is at most $\epsilon$ times the norm of $U_\mu\big[\frac{\partial H}{\partial\nu}\big|_{\partial\Omega_\mu}\big]$ in $H^{-1/2}_0$. In general, an error bound in the mean square sense with respect to a probability measure on the input functions does not imply such an estimate.

\section{Sharp convergence rates and size of the networks}\label{sec:rate}
Theorems \ref{thm:main} and \ref{thm:mainfno} do not give the size of the networks. In this section, we determine the order of the errors in $n$ and $L$, and we bound the size of both networks. The proofs are based on the structure of the kernel in \eqref{eq:Tkernel}. For $\tau\ge0$ and $2\pi$-periodic functions of $s$ and $t$, we use the norm
$$
\|f\|_{H^\tau}=\bigg[\sum_{j,k\in\Z}(1+j^2+k^2)^\tau\,|\hat f_{jk}|^2\bigg]^{1/2}\qquad\mbox{for}\qquad f(s,t)=\sum_{j,k\in\Z}\hat f_{jk}\,e^{i(js+kt)}.
$$

\subsection{Structure of the kernel}
For an admissible parametrization $\mu$, let
$$
q_\mu(s,t)=\frac{\mu(s)-\mu(t)}{e^{is}-e^{it}}\quad\mbox{for }s-t\notin2\pi\Z\qquad\mbox{and}\qquad q_\mu(t,t)=\frac{\mu'(t)}{i\,e^{it}}.
$$
This function depends linearly on $\mu$. For $\mu=e^{il\cdot}$ and $\mu=e^{-il\cdot}$ with $l\in\N$, it is given by
\begin{equation}\label{eq:quotient}
\frac{e^{ils}-e^{ilt}}{e^{is}-e^{it}}=\sum_{j=0}^{l-1}e^{ijs+i(l-1-j)t}\qquad\mbox{and}\qquad\frac{e^{-ils}-e^{-ilt}}{e^{is}-e^{it}}=-\sum_{j=1}^{l}e^{-ijs-i(l+1-j)t}.
\end{equation}
Since $\mu(s)-\mu(t)=(e^{is}-e^{it})\,q_\mu(s,t)$ and $\mathrm{Re}\big[\frac{e^{is}}{e^{is}-e^{it}}\big]=\frac12$, \eqref{eq:Tkernel} becomes
\begin{equation}\label{eq:kappaq}
\kappa_\mu(s,t)=\frac1{4\pi}+\frac1{2\pi}\,\mathrm{Im}\bigg[\frac1{q_\mu(s,t)}\,\frac{\partial q_\mu}{\partial s}(s,t)\bigg].
\end{equation}
Hence, at each point $(s,t)$, the kernel is a fixed function of two complex numbers that depend linearly on $\mu$. Moreover, it is the derivative of the argument of $q_\mu$ up to constants, which leads to the symmetry of its Fourier coefficients in the following lemma.

\begin{lemma}\label{lem:kernel}
Let $\beta>0$, let $\mathcal F$ be a set of admissible parametrizations that is compact in $C^2$ and bounded in $H^{\frac52+\beta}$, and let $\mathcal F^*$ and $L_0$ be as in Lemma \ref{lem:Fstar}. For $\mu\in\mathcal F^*$, let $\hat\kappa_{jk}$ be the Fourier coefficients of $\kappa_\mu$. Then,
\begin{equation}\label{eq:symm}
k\,\hat\kappa_{jk}=j\,\hat\kappa_{kj}\qquad\mbox{for }j,k\in\Z,
\end{equation}
and the matrix of $T_\mu$ with respect to the orthonormal basis $\{|k|^{1/2}e^{ik\cdot}\}_{k\neq0}$ of $H^{-1/2}_0$ is
\begin{equation}\label{eq:entries}
\bigg(2\pi\,\Big|\frac km\Big|^{1/2}\,\hat\kappa_{m,-k}\bigg)_{m,k\neq0}.
\end{equation}
Moreover, there is a constant $C>0$ such that
$$
\|\kappa_\mu\|_{H^{1+\beta}}\le C\quad\mbox{for }\mu\in\mathcal F^*\qquad\mbox{and}\qquad\|\kappa_\mu-\kappa_{\mu_L}\|_{H^0}\le C\,L^{-(1+\beta)}\quad\mbox{for }\mu\in\mathcal F,\ L\ge L_0.
$$
\end{lemma}
\begin{proof}
In the following, $C$ denotes positive constants that do not depend on $\mu$ and $L$. The set $\mathcal F^*$ is bounded in $H^{\frac52+\beta}$, since $\|\mu_L\|_{H^{\frac52+\beta}}\le\|\mu\|_{H^{\frac52+\beta}}$. By \eqref{eq:gammaLip}, there is a positive constant $c$ with $\gamma[\mu]\ge c$ for all $\mu\in\mathcal F^*$, and $|e^{is}-e^{it}|\le|s-t|$ gives $|q_\mu|\ge c$.

The sums in \eqref{eq:quotient} have $l$ terms, the frequencies in $s$ and $t$ are at most $l$ in absolute value, and the terms for different $\hat\mu_l$ have different frequencies. Hence,
\begin{align*}
\|q_\mu\|_{H^{2+\beta}}^2&\le\sum_{l\neq0}|l|\,(1+2l^2)^{2+\beta}\,|\hat\mu_l|^2\le C\,\|\mu\|_{H^{\frac52+\beta}}^2\le C,\\
\|q_\mu-q_{\mu_L}\|_{H^1}^2&\le\sum_{|l|>L}|l|\,(1+2l^2)\,|\hat\mu_l|^2\le3\,L^{-2(1+\beta)}\,\|\mu\|_{H^{\frac52+\beta}}^2.
\end{align*}
In the same way, $q_\mu$ and its first derivatives are bounded by $C\sum_{l\in\Z}l^2|\hat\mu_l|\le C$.

We next bound $\frac1{q_\mu}$ in $H^{2+\beta}$. We have
\begin{equation}\label{eq:reciprocal}
\frac{\partial}{\partial s}\bigg[\frac1{q_\mu}\bigg]=-\frac1{q_\mu^2}\,\frac{\partial q_\mu}{\partial s}\qquad\mbox{and}\qquad\frac{\partial}{\partial t}\bigg[\frac1{q_\mu}\bigg]=-\frac1{q_\mu^2}\,\frac{\partial q_\mu}{\partial t}.
\end{equation}
Since $\frac1{q_\mu^2}$ and its first derivatives are bounded by $C$, the right-hand sides are bounded in $H^1$, and thus $\frac1{q_\mu}$ is bounded in $H^2$. For $\tau>1$, we have $\sum_{j,k\in\Z}(1+j^2+k^2)^{-\tau}<\infty$, so that the product of two functions in $H^\tau$ belongs to $H^\tau$, and its norm is bounded by a constant multiple of the product of their norms. Hence, if $\frac1{q_\mu}$ is bounded in $H^\tau$ with $\tau\ge2$, then \eqref{eq:reciprocal} shows that it is bounded in $H^{\min\{\tau,1+\beta\}+1}$. After finitely many steps, $\frac1{q_\mu}$ is bounded in $H^{2+\beta}$. The bound for $\kappa_\mu$ follows from \eqref{eq:kappaq}. Moreover,
$$
\frac1{q_\mu}\,\frac{\partial q_\mu}{\partial s}-\frac1{q_{\mu_L}}\,\frac{\partial q_{\mu_L}}{\partial s}=\frac1{q_\mu}\,\frac{\partial(q_\mu-q_{\mu_L})}{\partial s}-\frac{q_\mu-q_{\mu_L}}{q_\mu\,q_{\mu_L}}\,\frac{\partial q_{\mu_L}}{\partial s}
$$
gives $\|\kappa_\mu-\kappa_{\mu_L}\|_{H^0}\le C\,\|q_\mu-q_{\mu_L}\|_{H^1}\le C\,L^{-(1+\beta)}$.

It remains to show \eqref{eq:symm} and \eqref{eq:entries}. Since $q_\mu(s,t)=q_\mu(t,s)$, \eqref{eq:kappaq} gives
$$
\kappa_\mu(t,s)=\frac1{4\pi}+\frac1{2\pi}\,\mathrm{Im}\bigg[\frac1{q_\mu(s,t)}\,\frac{\partial q_\mu}{\partial t}(s,t)\bigg].
$$
In a neighborhood of each point, $q_\mu$ has a logarithm of class $C^1$. Hence, in the sense of distributions,
$$
\frac{\partial}{\partial t}\,\kappa_\mu(s,t)=\frac1{2\pi}\,\mathrm{Im}\bigg[\frac{\partial^2}{\partial s\,\partial t}\,\ln q_\mu(s,t)\bigg]=\frac{\partial}{\partial s}\,\kappa_\mu(t,s),
$$
and \eqref{eq:symm} follows by comparing the Fourier coefficients. By \eqref{eq:Tkernel}, $T_\mu[e^{ik\cdot}]=2\pi\sum_{m\in\Z}\hat\kappa_{m,-k}\,e^{im\cdot}$, which gives \eqref{eq:entries}.
\end{proof}

\begin{theorem}[Finite sections]\label{thm:rate}
Let $\beta>0$, and let $\mathcal F$ be a set of admissible parametrizations that is compact in $C^2$ and bounded in $H^{\frac52+\beta}$. There are $L_0\in\N$ and a constant $C>0$ such that, for all $n\in\N$ and $L\ge L_0$,
\begin{equation}\label{eq:rate}
\sup_{\mu\in\mathcal F}\|T_\mu-P_nT_{\mu_L}P_n\|\le C\,\big(n^{-(1+\beta)}+L^{-(1+\beta)}\big).
\end{equation}
\end{theorem}
\begin{proof}
Let $\mathcal F^*$ and $L_0$ be as in Lemma \ref{lem:Fstar}, and let $\mu\in\mathcal F^*$. By \eqref{eq:symm}, we have $\hat\kappa_{m,-k}=-\frac mk\,\hat\kappa_{-k,m}$ for $m,k\neq0$. Hence, the absolute value of the entry in \eqref{eq:entries} is at most $2\pi\,|\hat\kappa_{m,-k}|$ for $|k|\le|m|$ and at most $2\pi\,|\hat\kappa_{-k,m}|$ for $|k|\ge|m|$. Since the operator norm is at most the Euclidean norm of the entries, Lemma \ref{lem:kernel} gives
$$
\|T_\mu-P_nT_\mu P_n\|^2\le8\pi^2\sum_{j^2+k^2>n^2}|\hat\kappa_{jk}|^2\le8\pi^2\,n^{-2(1+\beta)}\,\|\kappa_\mu\|_{H^{1+\beta}}^2\le C\,n^{-2(1+\beta)}.
$$
The entries of $T_\mu-T_{\mu_L}$ are given by the Fourier coefficients of $\kappa_\mu-\kappa_{\mu_L}$, which also satisfy \eqref{eq:symm}. In the same way, for $\mu\in\mathcal F$ and $L\ge L_0$,
$$
\|T_\mu-T_{\mu_L}\|^2\le8\pi^2\,\|\kappa_\mu-\kappa_{\mu_L}\|_{H^0}^2\le C\,L^{-2(1+\beta)}.
$$
Since $\mu_L\in\mathcal F^*$, the claim follows from
\[
\|T_\mu-P_nT_{\mu_L}P_n\|\le\|T_\mu-T_{\mu_L}\|+\|T_{\mu_L}-P_nT_{\mu_L}P_n\|\le C\,L^{-(1+\beta)}+C\,n^{-(1+\beta)}.\qedhere
\]
\end{proof}

\subsection{Lower bound}
The following lower bound shows that the exponent $1+\beta$ in Theorem \ref{thm:rate} is optimal. It holds for all networks with given $n$ and $L$, regardless of their width, their depth and the activation function.

\begin{proposition}[Lower bound]\label{prop:lower}
Let $\beta>0$, and let $\mathcal F$ be the set of all admissible parametrizations $\mu$ with
$$
\|\mu\|_{H^{\frac52+\beta}}\le2\,\|e^{i\cdot}\|_{H^{\frac52+\beta}}\qquad\mbox{and}\qquad\gamma[\mu]\ge\frac12\,\gamma[e^{i\cdot}].
$$
There is a constant $c>0$ such that, for all $n,L\in\N$, all branch nets $\mathbf g$ and all FNOs $\mathbf h$,
$$
\sup_{\mu\in\mathcal F}\|T_\mu-T_\mu^{\rm D}\|\ge c\,\Big(n^{-(1+\beta)}+L^{-(1+\beta)}\Big)\qquad\mbox{and}\qquad\sup_{\mu\in\mathcal F}\|T_\mu-T_\mu^{\rm F}\|\ge c\,n^{-(1+\beta)}.
$$
\end{proposition}
\begin{proof}
For $n\in\N$, let
$$
\mu(t)=e^{it}+\epsilon\sum_{l=2n+1}^{4n+1}e^{-ilt}\qquad\mbox{with}\qquad\epsilon=\delta\,n^{-(3+\beta)},
$$
where the constant $0<\delta<\frac1{15}$ depends only on $\beta$. We first show that $\mu\in\mathcal F$ if $\delta$ is small enough. Since $1+(4n+1)^2\le26n^2$ and the sum has $2n+1\le3n$ terms,
\begin{align*}
\|\mu-e^{i\cdot}\|_{H^{\frac52+\beta}}^2&\le3n\,\epsilon^2\,(26n^2)^{\frac52+\beta}=3\cdot26^{\frac52+\beta}\,\delta^2,\\
\sup_{t\in\R}|\mu'(t)-ie^{it}|&\le\epsilon\sum_{l=2n+1}^{4n+1}l\le15\,n^2\,\epsilon\le15\,\delta.
\end{align*}
By \eqref{eq:gammaLip}, the conditions on the norm and on $\gamma[\mu]$ hold for small $\delta$. The value of \eqref{eq:area} is $\pi\big(1-\epsilon^2\sum_{l=2n+1}^{4n+1}l\big)>0$, so that $\mu$ is admissible.

Next, we compute some entries of the matrix of $T_\mu$. By \eqref{eq:quotient}, we have
$$
q_\mu(s,t)=1-w(s,t),\qquad w(s,t)=\epsilon\sum_{l=2n+1}^{4n+1}\,\sum_{j=1}^l\,e^{-ijs-i(l+1-j)t},\qquad|w|\le15\,\delta<1.
$$
Hence, \eqref{eq:kappaq} gives
$$
\kappa_\mu(s,t)=\frac1{4\pi}-\frac1{2\pi}\sum_{m=1}^\infty\frac1m\,\mathrm{Im}\bigg[\frac{\partial}{\partial s}\,w(s,t)^m\bigg].
$$
The function $w^m$ is a linear combination of $e^{-ijs-ikt}$ with $j,k\ge1$ and $j+k\ge m(2n+2)$, and its complex conjugate is a linear combination of $e^{ijs+ikt}$. For $n+1\le j,k\le2n+1$, we have $2n+1\le j+k-1\le4n+1$ and $j+k<2(2n+2)$. Hence, only the term with $m=1$ contributes to the Fourier coefficient of $\kappa_\mu$ with the indices $(-j,-k)$, and it is equal to
$$
-\frac\epsilon{2\pi}\cdot\frac{-ij}{2i}=\frac{\epsilon\,j}{4\pi}.
$$
By \eqref{eq:entries}, the entry of the matrix of $T_\mu$ in the row $-j$ and the column $k$ is
\begin{equation}\label{eq:lowentry}
2\pi\,\Big(\frac kj\Big)^{1/2}\,\frac{\epsilon\,j}{4\pi}=\frac\epsilon2\,\sqrt{jk}\qquad\mbox{for }n+1\le j,k\le2n+1.
\end{equation}
Such entries also follow from the matrix representation in \cite{Jung:2021:SEL}, since $\mu$ is the boundary value of a conformal mapping of the exterior of the unit disk.

The matrix \eqref{eq:lowentry} has rank one, and its norm is $\frac\epsilon2\sum_{j=n+1}^{2n+1}j\ge\frac\epsilon2\,n^2$. By \eqref{eq:TD} and \eqref{eq:TF}, $T_\mu^{\rm D}$ and $T_\mu^{\rm F}$ vanish on $e^{ik\cdot}$ for $|k|>n$. Therefore,
$$
\|T_\mu-T_\mu^{\rm D}\|\ge\frac\epsilon2\,n^2=\frac\delta2\,n^{-(1+\beta)}\qquad\mbox{and}\qquad\|T_\mu-T_\mu^{\rm F}\|\ge\frac\delta2\,n^{-(1+\beta)}.
$$

For the bound in $L$, we take the same $\mu$ with $L$ in place of $n$, so that $\|T_\mu\|\ge\frac\delta2\,L^{-(1+\beta)}$. For $\tilde\mu(t)=e^{it}$, the kernel $\kappa_{\tilde\mu}=\frac1{4\pi}$ is constant, so that $T_{\tilde\mu}=0$. Since $\mu_L=\tilde\mu$, \eqref{eq:TDmuL} gives $T_\mu^{\rm D}=T_{\tilde\mu}^{\rm D}$. Therefore,
$$
\|T_\mu\|\le\|T_\mu-T_\mu^{\rm D}\|+\|T_{\tilde\mu}-T_{\tilde\mu}^{\rm D}\|,
$$
so that one of the two terms is at least $\frac12\|T_\mu\|$. Since $\mu,\tilde\mu\in\mathcal F$, the claim follows.
\end{proof}

By Section \ref{sec:classes}, this set $\mathcal F$ satisfies the assumptions of Theorem \ref{thm:rate}. Hence, the finite sections attain the optimal order among all operators $T_\mu^{\rm D}$ with given $n$ and $L$. The lower bound is caused by the truncation of the input to $|l|\le L$ and of the operators to $|k|\le n$. It is not a lower bound in terms of the number of parameters. The bound for the FNO has no term with $L$, since its input is the function $\mu$ itself. For DeepONets, lower bounds of the error in a mean square sense were derived in \cite{Lanthaler:2022:EED}.

\subsection{Size of the networks}
We show that both networks attain the optimal rate, and we bound their size. By \eqref{eq:kappaq}, it suffices to approximate the function $\mathrm{Im}\big[\frac WV\big]$ of two complex variables and to replace the integrals by sums over equispaced points. In this way, the rate does not deteriorate as the input dimension $4L+2$ of the branch net tends to infinity. The function $\mathrm{Im}\big[\frac WV\big]$ is the derivative of $\ln|V-i\eta W|$ with respect to $\eta$ at $\eta=0$, so that we first approximate $\ln|z|$ for $z\in\C$.

\begin{lemma}\label{lem:net}
Let $\sigma=\tanh$ and $0<c<R$. There is a constant $C>0$ such that, for every $0<\delta\le\frac12$, there is a function $f$ on $\C^2$ with
$$
\bigg|\,\mathrm{Im}\bigg[\frac WV\bigg]-f(V,W)\bigg|\le\delta\qquad\mbox{for }c\le|V|\le R,\ |W|\le R,
$$
where $f(V,W)$ is a sum of at most $C\,\big(\ln\frac1\delta\big)^2$ terms $a\,\sigma(\xi\cdot(V,W)+\theta)$ with real parameters.
\end{lemma}
\begin{proof}
We first show that there is a function $f_1$ on $\C$ with $\big|\ln|z|-f_1(z)\big|\le\delta$ for $c\le|z|\le R$ that is a sum of at most $C\,\big(\ln\frac1\delta\big)^2$ terms $a\,\sigma(\xi\cdot z+\theta)$. Let $\rho^{-1}=1-\frac{c^2}{R^2}$ and $d\in\N$. The power series of the logarithm gives
$$
\Bigg|\ln|z|-\ln R+\sum_{l=1}^d\frac1{2l}\bigg(1-\frac{|z|^2}{R^2}\bigg)^l\,\Bigg|\le C\,\rho^{-d}\qquad\mbox{for }c\le|z|\le R.
$$
Let $\phi_j=\frac{2\pi j}{2d+1}$ for $1\le j\le2d+1$. By the binomial theorem,
$$
|z|^{2l}=4^l\,\binom{2l}l^{-1}\,\frac1{2d+1}\sum_{j=1}^{2d+1}\mathrm{Re}\big[e^{-i\phi_j}z\big]^{2l}\qquad\mbox{for }0\le l\le d.
$$
This is a representation by ridge functions, which exists for all polynomials \cite{Pinkus:1999:ATM}. Hence, there is a polynomial $G$ of degree $2d$ with
$$
\bigg|\ln|z|-\frac1{2d+1}\sum_{j=1}^{2d+1}G\Big(\mathrm{Re}\big[e^{-i\phi_j}z\big]\Big)\bigg|\le C\,\rho^{-d}\qquad\mbox{for }c\le|z|\le R.
$$
By \cite{DeRyck:2021:AFT}, $G$ is approximated on $[-R,R]$ with an error of at most $\rho^{-d}$ by a sum of a constant and at most $3d+3$ terms $a\,\sigma(wx+\theta)$. The constant is a multiple of $\sigma(1)$. This gives $f_1$ with at most $(2d+1)(3d+4)$ terms and an error of at most $C\rho^{-d}$, and we take the smallest $d$ such that this is at most $\delta$.

For $f$, we may assume that $\delta\le\frac c{2R}$. The function $\ln|V-i\eta W|$ is smooth in $|\eta|\le\frac c{2R}$ with derivatives bounded by $C$, and its derivative at $\eta=0$ is $\mathrm{Re}\big[\frac{-iW}V\big]=\mathrm{Im}\big[\frac WV\big]$. By Taylor's formula,
$$
\bigg|\,\mathrm{Im}\bigg[\frac WV\bigg]-\frac{\ln|V-i\delta W|-\ln|V+i\delta W|}{2\delta}\bigg|\le C\,\delta^2.
$$
We have $\frac c2\le|V\pm i\delta W|\le2R$. Therefore, we take $f_1$ for $\frac c2$, $2R$ and $\delta^2$ in place of $c$, $R$ and $\delta$, and
$$
f(V,W)=\frac{f_1(V-i\delta W)-f_1(V+i\delta W)}{2\delta}
$$
has an error of at most $C\delta^2+\delta\le C\delta$. The claim follows after replacing $\delta$ by $\frac\delta C$.
\end{proof}

\begin{theorem}[Size of the networks]\label{thm:size}
Let $\beta>0$, and let $\mathcal F$ be a set of admissible parametrizations that is compact in $C^2$ and bounded in $H^{\frac52+\beta}$. Let $\sigma=\tanh$. There is a constant $C>0$ such that, for every integer $n\ge2$, there exists a branch net $\mathbf g$ with $L=n$ such that
$$
\sup_{\mu\in\mathcal F}\|T_\mu-T_\mu^{\rm D}\|\le C\,n^{-(1+\beta)}\qquad\mbox{and}\qquad p\le C\,n^2\,(\ln n)^2,
$$
and there exists an FNO $\mathbf h$ with two Fourier layers and $M=2n$ such that
$$
\sup_{\mu\in\mathcal F}\|T_\mu-T_\mu^{\rm F}\|\le C\,n^{-(1+\beta)}\qquad\mbox{and the width of $\mathbf h$ is at most}\quad C\,n\,(\ln n)^2.
$$
\end{theorem}
\begin{proof}
Let $\mathcal F^*$ and $L_0$ be as in Lemma \ref{lem:Fstar}. For $n<L_0$, the claim holds with networks that vanish identically after increasing $C$, so that we may assume $n\ge L_0$. We put
$$
L=n,\qquad K=4n,\qquad s_j=\frac{2\pi j}K\quad\mbox{for }1\le j\le K,\qquad\delta=n^{-(1+\beta)}.
$$
By the proof of Lemma \ref{lem:kernel}, there are constants $0<c<R$ with $c\le|q_\mu|\le R$ and $\big|\frac{\partial q_\mu}{\partial s}\big|\le R$ for all $\mu\in\mathcal F^*$. Let $f$ be as in Lemma \ref{lem:net}. By \eqref{eq:kappaq},
\begin{equation}\label{eq:fkappa}
\bigg|\,\frac1{2\pi}\,f\Big(q_{\mu_L},\frac{\partial q_{\mu_L}}{\partial s}\Big)-\Big(\kappa_{\mu_L}-\frac1{4\pi}\Big)\bigg|\le\delta.
\end{equation}

We first construct the DeepONet. For $|m|,|k|\le n$, let
$$
\hat f_{mk}=\frac1{2\pi K^2}\sum_{j,l=1}^Ke^{-ims_j-iks_l}\,f\Big(q_{\mu_L}(s_j,s_l),\frac{\partial q_{\mu_L}}{\partial s}(s_j,s_l)\Big).
$$
As in the proof of Theorem \ref{thm:rate}, we use \eqref{eq:entries} for $|k|\le|m|$ and \eqref{eq:symm} for $|k|>|m|$, and we define
$$
\mathbf g[\mu]_{mk}=2\pi\,\Big|\frac km\Big|^{1/2}\,\hat f_{m,-k}\quad\mbox{for }|k|\le|m|,\qquad\mathbf g[\mu]_{mk}=-2\pi\,\frac mk\,\Big|\frac km\Big|^{1/2}\,\hat f_{-k,m}\quad\mbox{for }|k|>|m|.
$$
Since $q_{\mu_L}$ and $\frac{\partial q_{\mu_L}}{\partial s}$ are linear in $\mu_L$, this is a branch net with
$$
p\le C\,K^2\,(\ln n)^2\le C\,n^2\,(\ln n)^2.
$$
Let $\hat\kappa_{jk}$ be the Fourier coefficients of $\kappa_{\mu_L}$. By Lemma \ref{lem:kernel}, they are absolutely summable, and
$$
\frac1{K^2}\sum_{j,l=1}^Ke^{-ims_j-iks_l}\,\kappa_{\mu_L}(s_j,s_l)=\sum_{j,l\in\Z}\hat\kappa_{m+jK,\,k+lK}.
$$
The constant $\frac1{4\pi}$ in \eqref{eq:fkappa} does not contribute to $\hat f_{mk}$ for $m,k\neq0$. Hence, \eqref{eq:fkappa} and Parseval's identity for the discrete Fourier transform give
$$
\sum_{0<|m|,|k|\le n}|\hat f_{mk}-\hat\kappa_{mk}|^2\le2\,\delta^2+2\sum_{0<|m|,|k|\le n}\bigg|\sum_{(j,l)\neq(0,0)}\hat\kappa_{m+jK,\,k+lK}\bigg|^2.
$$
For $(j,l)\neq(0,0)$ and $|m|,|k|\le n=\frac K4$, we have $(m+jK)^2+(k+lK)^2\ge\frac12K^2(j^2+l^2)$. Since $\sum_{(j,l)\neq(0,0)}(j^2+l^2)^{-(1+\beta)}<\infty$, the Cauchy--Schwarz inequality and Lemma \ref{lem:kernel} give
\begin{equation}\label{eq:alias}
\sum_{0<|m|,|k|\le n}|\hat f_{mk}-\hat\kappa_{mk}|^2\le2\,\delta^2+C\,K^{-2(1+\beta)}\,\|\kappa_{\mu_L}\|_{H^{1+\beta}}^2\le C\,n^{-2(1+\beta)}.
\end{equation}
By \eqref{eq:entries} and \eqref{eq:symm}, the matrix of $P_nT_{\mu_L}P_n$ is given by the formulas for $\mathbf g[\mu]$ with $\hat\kappa$ in place of $\hat f$, where the factors are at most $2\pi$ in absolute value. Therefore, $\|P_nT_{\mu_L}P_n-T_\mu^{\rm D}\|\le C\,n^{-(1+\beta)}$, and the claim for the DeepONet follows from \eqref{eq:rate} with $L=n$.

We next construct the FNO with the same $K$, $\delta$ and $f$. By \eqref{eq:quotient}, the functions
$$
V_j(t)=e^{it}\,q_{\mu_L}(t,t+s_j)\qquad\mbox{and}\qquad W_j(t)=e^{it}\,\frac{\partial q_{\mu_L}}{\partial s}(t,t+s_j)
$$
are linear combinations of $\hat\mu_l\,e^{ilt}$, $|l|\le n$, where $\frac{\partial q_{\mu_L}}{\partial s}$ is the derivative with respect to the first variable. As in Appendix \ref{app:fno}, for each term $a\,\sigma(\xi\cdot(V,W)+\theta)$ of $f$ and each $j$, the function $\sigma\big(\xi\cdot(V_j(t),W_j(t))+\theta\big)$ is a component of a Fourier layer \eqref{eq:layer} with $Q=0$ and $M=n$. The number of these components is at most $C\,K\,(\ln n)^2$, and the functions
$$
A_k(t)=\frac1K\sum_{j=1}^Ke^{iks_j}\,f\big(V_j(t),W_j(t)\big),\qquad0<|k|\le n,
$$
are linear combinations of them. Let $\hat A_{k,m}$ be the Fourier coefficients of $A_k$. We define $B_k$ by
\begin{equation}\label{eq:Bk}
e^{ikt}B_k(t)=\sum_{|m|\ge|k|}\hat A_{k,m-k}\,e^{imt}-\sum_{0<|m|<|k|}\frac mk\,\hat A_{-m,m-k}\,e^{imt}.
\end{equation}
The function $B_k-A_k$ is a linear combination of $\hat A_{k,m-k}\,e^{i(m-k)t}$ and $\hat A_{-m,m-k}\,e^{i(m-k)t}$ with $|m|<|k|$, where $|m-k|\le2n$. Hence, $\mathrm{Re}[B_k]$ and $\mathrm{Im}[B_k]$ are of the form $Qv(t)+\sum_{|m|\le2n}R_m\,\hat v_m\,e^{imt}$, where $v$ is the output of the first Fourier layer. As in \cite{DeRyck:2021:AFT}, we approximate products by differences of the second order of $\sigma$. Since $\sigma''(1)\neq0$, we have
$$
\frac{\sigma(1+\eta(x+y))+\sigma(1-\eta(x+y))-\sigma(1+\eta(x-y))-\sigma(1-\eta(x-y))}{4\,\eta^2\,\sigma''(1)}\longrightarrow xy\qquad\mbox{as }\eta\to0
$$
uniformly for bounded $x,y\in\R$. We apply this to the products of $\cos(kt)$ and $\sin(kt)$ with $\mathrm{Re}[B_k(t)]$ and $\mathrm{Im}[B_k(t)]$. Hence, there is a second Fourier layer with $M=2n$ and at most $32\,n$ components, where $1\pm\eta\cos(kt)$ and $1\pm\eta\sin(kt)$ belong to the bias $b(t)$, and a pointwise linear projection such that
\begin{equation}\label{eq:hB}
\sup_{\mu\in\mathcal F}\,\sup_{t\in\R}\,\big|\mathbf h_k[\mu](t)-e^{ikt}B_k(t)\big|\le\frac\delta n\qquad\mbox{for }0<|k|\le n.
\end{equation}
The width of $\mathbf h$ is at most $C\,K\,(\ln n)^2\le C\,n\,(\ln n)^2$.

It remains to estimate the error. Since $\frac1K\sum_{j=1}^Ke^{ils_j}$ is equal to $1$ for $l\in K\Z$ and vanishes otherwise, we have
$$
\frac{2\pi}K\sum_{j=1}^Ke^{iks_j}\,\kappa_{\mu_L}(t,t+s_j)=2\pi\sum_{m\in\Z}\,\sum_{l\in\Z}\hat\kappa_{m-lK,\,lK-k}\,e^{i(m-k)t}.
$$
The factor $e^{it}$ in $V_j$ and $W_j$ does not change $\mathrm{Im}\big[\frac{W_j}{V_j}\big]$, so that \eqref{eq:fkappa} applies to $f(V_j,W_j)$, and the constant $\frac1{4\pi}$ does not contribute for $0<|k|\le n$. By Bessel's inequality for the sums over $j$ and Parseval's identity in $t$,
$$
\sum_{0<|k|\le n}\,\sum_{m\in\Z}\big|\hat A_{k,m-k}-2\pi\,\hat\kappa_{m,-k}\big|^2\le8\pi^2\,\delta^2+8\pi^2\sum_{0<|k|\le n}\,\sum_{m\in\Z}\bigg|\sum_{l\neq0}\hat\kappa_{m-lK,\,lK-k}\bigg|^2\le C\,n^{-2(1+\beta)},
$$
where the last inequality follows as in \eqref{eq:alias}, since $|lK-k|\ge\frac34|l|K$ and the pairs $(m-lK,lK-k)$ are distinct. By \eqref{eq:symm} and \eqref{eq:Bk}, the coefficient of $e^{imt}$ in $T_{\mu_L}[e^{ik\cdot}](t)-e^{ikt}B_k(t)$ is
$$
2\pi\,\hat\kappa_{m,-k}-\hat A_{k,m-k}\quad\mbox{for }|m|\ge|k|\qquad\mbox{and}\qquad-\frac mk\,\Big(2\pi\,\hat\kappa_{-k,m}-\hat A_{-m,m-k}\Big)\quad\mbox{for }0<|m|<|k|.
$$
The corresponding entries of the matrix are obtained by the factor $\big|\frac km\big|^{1/2}$, and $\big|\frac km\big|^{1/2}\le1$ in the first case and $\big|\frac mk\big|\,\big|\frac km\big|^{1/2}\le1$ in the second case. Hence, the Euclidean norm of these entries is at most $C\,n^{-(1+\beta)}$. By \eqref{eq:TFnorm} and \eqref{eq:hB}, the difference between $\mathbf h_k[\mu](t)$ and $e^{ikt}B_k(t)$ changes the operator by at most $2\,\delta$ in the operator norm, so that
$$
\|T_{\mu_L}P_n-T_\mu^{\rm F}\|\le C\,n^{-(1+\beta)}.
$$
By the proof of Theorem \ref{thm:rate}, $\|T_\mu-T_{\mu_L}\|$ and $\|T_{\mu_L}(I-P_n)\|$ are also bounded by $C\,n^{-(1+\beta)}$, and the claim follows.
\end{proof}

By Proposition \ref{prop:lower}, the rate in Theorem \ref{thm:size} is optimal for given $n$ and $L=n$. Up to the factor $(\ln n)^2$, the bound for $p$ is the number of the entries of the matrix $\mathbf g[\mu]$. The bound for the width of the FNO is smaller, since the Fourier layers act at every point $t$ and only one of the two integrals is replaced by a sum. By the proof of Corollary \ref{cor:res}, the resolvent is also approximated with the rate $n^{-(1+\beta)}$ for large $n$. For the solution operators of some partial differential equations, bounds on the size of FNOs were derived in \cite{Kovachki:2021:UAE}.

\subsection{Comparison with the approximation of holomorphic maps}
Algebraic rates of deep ReLU networks are known for holomorphic maps between Hilbert spaces \cite{Herrmann:2024:NSO}, and Harbrecht and Schwab \cite{Harbrecht:2026:NSO} obtained algebraic rates for shape-to-solution maps that are uniform over a class of shapes. Theorem \ref{thm:size} differs from these results in the output, in the method and in the lower bound.

A shape-to-solution map is approximated for given data of the problem. In contrast, the output of $T_\mu^{\rm D}$ and $T_\mu^{\rm F}$ is the operator itself, so that one network gives an approximation for all input functions, and the error bound carries over to the resolvent. The results in \cite{Harbrecht:2026:NSO,Herrmann:2024:NSO} are based on the holomorphic dependence on the parameters. Our proof does not use holomorphy. By \eqref{eq:kappaq}, only one function on a compact subset of $\R^4$ is approximated, independently of $n$ and $L$, and its approximation requires $C\,(\ln n)^2$ neurons at each point. For this reason, one hidden layer or two Fourier layers are sufficient. Finally, Proposition \ref{prop:lower} shows that the rate is attained and cannot be improved for given $n$ and $L$. On the other hand, holomorphy applies to a much larger class of problems, for which no such formula for the kernel is available.

\section{Numerical results}\label{sec:num}
The error of a trained network consists of the error of the truncation, which cannot be avoided by Proposition \ref{prop:lower}, and the error of the training. The aim of this section is to separate the two errors and to see how closely the trained networks attain the errors in Section \ref{sec:rate}. We first compute the errors of the finite sections in Theorem \ref{thm:rate}, and we then train networks as in Theorems \ref{thm:main}, \ref{thm:mainfno} and \ref{thm:eig}. For planar shapes, $P_nT_{\mu_L}P_n$ can be computed directly from the formula for the kernel without training, so that the aim is not to reduce the computing time. Except for the network in Table \ref{tab:shared}, the networks do not use the formula for the kernel.

\subsection{Shapes and finite sections}\label{sec:shapes}
\begin{figure}[ht]
\centering
\includegraphics{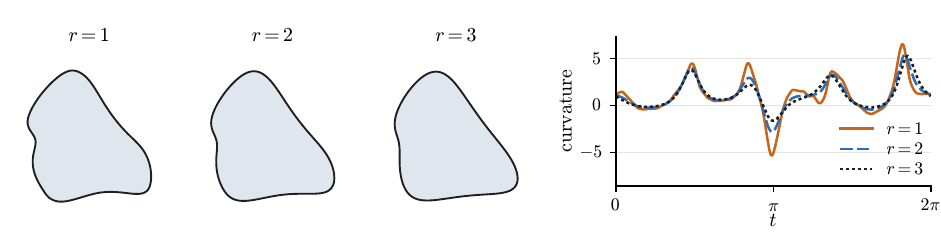}
\caption{A random shape for $r=1,2,3$ with the same random numbers, and the curvature of its boundary at $\mu(t)$.}
\label{fig:shapes}
\end{figure}

We consider the parametrizations
\begin{equation}\label{eq:shapes}
\mu(t)=e^{it}+\hat\mu_{-1}\,e^{-it}+\sum_{2\le|l|\le64}\hat\mu_l\,e^{ilt}\qquad\mbox{with}\qquad|\hat\mu_l|\le\frac14\,\bigg[1+\Big(\frac{|l|}3\Big)^{r+3.2}\bigg]^{-1},
\end{equation}
where the coefficients $\hat\mu_l$ are independent and uniformly distributed on these discs. Random boundaries given by trigonometric series with decaying coefficients were also used in \cite{Han:2026:GGN,Ling:2026:PPD,Meng:2024:SPD}. As in \cite{Ling:2026:PPD,Meng:2024:SPD}, we remove unsuitable curves. We only use the curves that are traversed counterclockwise and satisfy, on $256$ equispaced points,
$$
\gamma[\mu]\ge0.15\qquad\mbox{and}\qquad\min_{t\in\R}|\mu'(t)|\ge0.4.
$$
They satisfy the assumptions of Theorem \ref{thm:rate} with $\beta=r+\frac1{10}$. Figure \ref{fig:shapes} shows a shape for $r=1,2,3$ with the same random numbers. The boundary has fewer oscillations for larger $r$, which is also visible in its curvature.

For the networks, we take $r=2$. The median of $\|T_\mu\|$ over the $1000$ test shapes is $0.22$.

The reference matrices of $T_\mu$ are computed by \eqref{eq:entries} for $0<|m|,|k|\le64$ with the discrete Fourier transform on $256\times256$ equispaced points. In the same way, \eqref{eq:Skernel} and
$$
\ln|\mu(s)-\mu(t)|=\ln|q_\mu(s,t)|-\sum_{k\neq0}\frac1{2|k|}\,e^{ik(s-t)}
$$
give the matrix of $S_\mu$, and the matrix of $X_\mu$ is computed by Proposition \ref{prop:sym}.

\begin{figure}[t]
\centering
\includegraphics{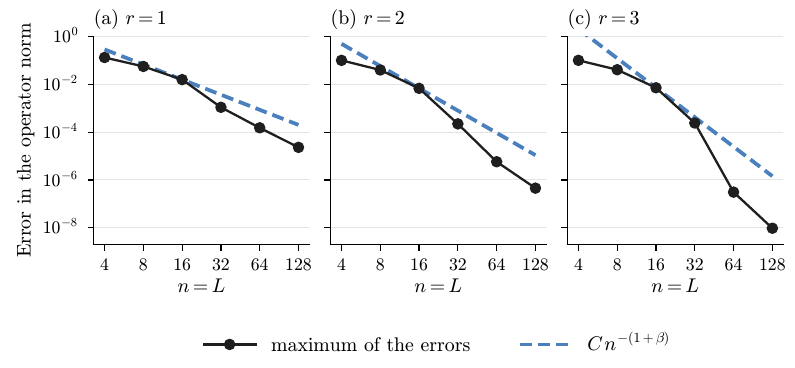}
\caption{Maximum of $\|T_\mu-P_nT_{\mu_L}P_n\|$ with $L=n$ over $100$ shapes for each $r$. The dashed lines show $C\,n^{-(1+\beta)}$ for $\beta=r+\frac1{10}$ with the smallest constant $C$ for which this is an upper bound.}
\label{fig:rate}
\end{figure}

For the finite sections $P_nT_{\mu_L}P_n$ with $L=n$, we take $100$ random curves for each $r=1,2,3$ as in \eqref{eq:shapes} with $|l|\le256$ in place of $|l|\le64$. The reference matrices are computed for $0<|m|,|k|\le256$ from $1024\times1024$ points. Figure \ref{fig:rate} shows the errors together with the rate in Theorem \ref{thm:rate}. For $r=1,2,3$, the medians of the errors decrease from $n=64$ to $n=128$ with the exponents $2.5$, $3.4$ and $4.5$, where $1+\beta$ is equal to $2.1$, $3.1$ and $4.1$. Hence, the errors for these random shapes decay slightly faster than in the worst case.

\subsection{Trained networks}
We take $\sigma=\tanh$ and $n=L\in\{4,6,8,10\}$. The branch net of the DeepONet has three hidden layers of width $512$, and the FNO has three Fourier layers \eqref{eq:layer} of width $64$ with $M=n$. For the eigenvalues, we train networks for $X_\mu$ and take the self-adjoint parts. The training and the test are summarized in Algorithm \ref{alg:train}, which follows the usual procedure for neural operators on variable domains, see for example \cite{Xiao:2026:DBF,Yin:2024:SFL}.

To define the losses and the errors, let $E=T_\mu-T_\mu^{\rm D}$ for the DeepONet, $E=T_\mu-T_\mu^{\rm F}$ for the FNO and $E=T_\mu-P_nT_{\mu_L}P_n$ for the finite section. We write
$$
E[e^{ik\cdot}](t)=\sum_{m\neq0}\hat E_{mk}\,e^{imt}\qquad\mbox{and}\qquad T_\mu[e^{ik\cdot}](t)=\sum_{m\neq0}\hat T_{mk}\,e^{imt}.
$$
The loss is the mean over the training shapes of one of the quantities
\begin{align}
&\|P_{2n}EP_n\|_{\rm HS}^2=\sum_{0<|m|\le2n}\ \sum_{0<|k|\le n}\frac{|k|}{|m|}\,|\hat E_{mk}|^2&&\mbox{(Hilbert--Schmidt loss)},\label{eq:HS}\\
&\sum_{0<|m|\le2n}\ \sum_{0<|k|\le n}\frac1{k^2}\,|\hat E_{mk}|^2&&\mbox{($L^2$ loss)},\label{eq:L2}\\
&\|P_{2n}EP_n\|^2=\sup_{\|u\|_{-1/2}=1}\|P_{2n}EP_n[u]\|_{-1/2}^2&&\mbox{(operator norm loss)}.\label{eq:OP}
\end{align}
The Hilbert--Schmidt loss is an upper bound of the operator norm loss, and it is used unless stated otherwise. The $L^2$ loss is the mean of
$$
\frac1{2\pi}\int_0^{2\pi}\big|P_{2n}E[u](t)\big|^2\,dt
$$
over random densities $u\in P_n[H^{-1/2}_0]$ whose coefficients $\hat u_k$, $0<|k|\le n$, are independent with mean $0$ and variance $k^{-2}$. See \cite{deHoop:2023:CRL} for this relation between the mean squared error and a weighted Hilbert--Schmidt norm. The $L^2$ loss corresponds to the mean squared error of the output functions, which is the usual loss in operator learning \cite{Kovachki:2023:NOL}.

For each test shape, we compute the error in the operator norm $\|E\|$ and the largest error of the eigenvalues as in Theorem \ref{thm:eig}. We also compute the relative $L^2$ error
\begin{equation}\label{eq:L2err}
\Bigg(\,\sum_{m\neq0}\ \sum_{0<|k|\le n}\frac{|\hat E_{mk}|^2}{k^2}\,\Bigg)^{1/2}\Bigg(\,\sum_{m\neq0}\ \sum_{0<|k|\le n}\frac{|\hat T_{mk}|^2}{k^2}\,\Bigg)^{-1/2}.
\end{equation}

\begin{algorithm}[t]
\caption{Training and test of the DeepONet and the FNO}
\label{alg:train}
\begin{algorithmic}[1]
\Require $n=L$, random training shapes and test shapes as in Section \ref{sec:shapes}
\Ensure errors of the operators and of the eigenvalues for the test shapes
\For{each shape $\mu$}
\State compute the matrices of $T_\mu$ and $S_\mu$ by the discrete Fourier transform
\State compute the matrix of $X_\mu=S_\mu^{1/2}\,T_\mu\,S_\mu^{-1/2}$
\EndFor
\State initialize the branch net $\mathbf g$ (DeepONet) or the Fourier layers $\mathbf h$ (FNO)
\For{each epoch and each batch of training shapes}
\State rotate, reflect and shift the shapes at random, and transform the matrices of $T_\mu$
\If{DeepONet}
\State evaluate the matrix $\mathbf g[\mu]$ of $T_\mu^{\rm D}$ at $(\hat\mu_{-L},\dots,\hat\mu_L)$
\Else
\State evaluate $\mathbf h_k[\mu](t)$, $0<|k|\le n$, at equispaced points $t$
\State compute the matrix of $P_{2n}T_\mu^{\rm F}$ by the discrete Fourier transform in $t$
\EndIf
\State compute the Hilbert--Schmidt loss, the $L^2$ loss or the operator norm loss over the batch
\State update the parameters by the Adam algorithm
\EndFor
\State compute $\|T_\mu-T_\mu^{\rm D}\|$ or $\|T_\mu-T_\mu^{\rm F}\|$ for each test shape as the spectral norm of a matrix
\State repeat the training with $X_\mu$ in place of $T_\mu$, and compute the errors of the eigenvalues
\end{algorithmic}
\end{algorithm}

\begin{figure}[t]
\centering
\includegraphics{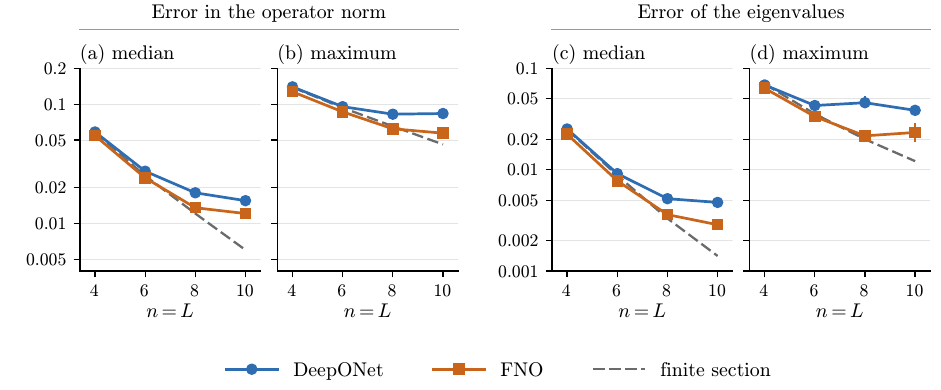}
\caption{Median and maximum of the errors over the $1000$ test shapes. (a), (b) $\|T_\mu-T_\mu^{\rm D}\|$ and $\|T_\mu-T_\mu^{\rm F}\|$. (c), (d) The largest error of the eigenvalues. The vertical lines show the range over the three trainings, and the dashed lines show the errors of the finite sections $P_nT_{\mu_L}P_n$, which are computed without training.}
\label{fig:num}
\end{figure}

We minimize the loss by the Adam algorithm \cite{Kingma:2015:AMS} with $150$ epochs over $16000$ training shapes, which are rotated, reflected and shifted in the variable $t$ at random, and with the initial learning rates $0.002$ for the DeepONet and $0.015$ for the FNO. Such a data augmentation by symmetries was used in \cite{Brandstetter:2022:LPS} for neural solvers of partial differential equations. After a linear increase in the first $200$ steps, the learning rates decrease by a cosine schedule \cite{Loshchilov:2017:SGD}. All results are mean values over three trainings.

The errors of the networks are compared with those of the finite sections. For every branch net, $T_\mu^{\rm D}=P_nT_\mu^{\rm D}P_n$ implies
$$
\|T_\mu-T_\mu^{\rm D}\|\ge\max\big\{\|(I-P_n)T_\mu\|,\,\|T_\mu(I-P_n)\|\big\}\ge\frac1{\sqrt2}\,\|T_\mu-P_nT_\mu P_n\|,
$$
where the second inequality holds since
$$
T_\mu-P_nT_\mu P_n=(I-P_n)T_\mu+P_nT_\mu(I-P_n)
$$
and the ranges of the two terms are orthogonal. Hence, for the same $n$, the error of the DeepONet is smaller than that of the finite section $P_nT_\mu P_n$ at most by the factor $\sqrt2$, regardless of the size and the training of the network. For the FNO, we have $\|T_\mu-T_\mu^{\rm F}\|\ge\|T_\mu(I-P_n)\|$.

By Figure \ref{fig:num}, the errors of both networks in the operator norm are close to those of the finite sections for $n\le6$, where the errors of the FNO can be smaller since its output is not restricted to the frequencies $|m|\le n$. For $n=10$, the medians are $2.6$ times as large for the DeepONet and $2.0$ times as large for the FNO as for the finite section. Hence, the error of the training dominates for larger $n$, and the rate in Theorem \ref{thm:size} is not observed for these networks. If the branch net has one hidden layer as in \eqref{eq:branch} with $p=1024$, the errors are larger and hardly decrease for $n\ge6$.

To see whether this is caused by the expressive power of the networks or by the training, we consider a branch net of a special form. As in the proof of Theorem \ref{thm:size}, the kernel is a function of two complex numbers that depend linearly on $\mu$, that is,
$$
\kappa_\mu=\frac1{2\pi}\,\mathrm{Im}\bigg[\frac{W_\mu}{V_\mu}\bigg],\qquad V_\mu(s,t)=\frac{\mu(s)-\mu(t)}{s-t},\quad W_\mu(s,t)=\frac{\mu'(s)-V_\mu(s,t)}{s-t}
$$
for $0<|s-t|\le\pi$. We approximate $\kappa_{\mu_L}$ at $K\times K$ equispaced points $(s,t)$ by
$$
\sum_{j=1}^{128}a_j\,\tanh\Big(\xi_j\cdot\big(V_{\mu_L}(s,t),W_{\mu_L}(s,t)\big)+\theta_j\Big),\qquad a_j,\theta_j\in\R,\quad\xi_j\in\R^4,
$$
where $\C^2$ is identified with $\R^4$, and we compute the matrix by the discrete Fourier transform. The network uses that the kernel is a function of $V_{\mu_L}$ and $W_{\mu_L}$, but not the function itself. It is a branch net \eqref{eq:branch} with $p=128\,K^2$, whose parameters are shared by all points, so that only $768$ real parameters are trained. We take $K=16,24,40$ for $n=4,8,16$, and we minimize the Hilbert--Schmidt loss by the Levenberg--Marquardt algorithm \cite{Marquardt:1963:ALS} with $150$ steps and $300$ training shapes in each step, where the step with the smallest loss over $1500$ further shapes is chosen. By Table \ref{tab:shared}, the errors are close to those of the finite sections for $n\le8$, and the median for $n=16$ is $0.0031$.

Since the parameters $a_j$, $\xi_j$ and $\theta_j$ do not depend on $n$ and $K$, the network that is trained for $n=8$ can also be used for larger $n$ without further training. For $n=16$ and $K=40$, the median decreases to $0.0026$. For comparison, the median of the lower bound $\frac1{\sqrt2}\|T_\mu-P_8T_\mu P_8\|$ for all DeepONets with $n=8$ is $0.0083$. Hence, this network approximates the kernel itself and is not restricted to the truncation in the training. For $n=32$ and $K=80$, the median hardly decreases further, so that the error of the approximation of the kernel remains. These results indicate that the larger errors in Figure \ref{fig:num} are mainly due to the training of general networks and not to their expressive power. For $n=8$, this network has the same median $0.0122$ if the $L^2$ loss is used, which indicates that the choice of the loss is less important if the error of the training is small.

\begin{table}[t]
\centering
\setlength{\abovecaptionskip}{0pt}
\setlength{\belowcaptionskip}{7pt}
\renewcommand{\arraystretch}{1.2}
\caption{The error $\|E\|$ over the test shapes for a branch net with shared parameters, which is trained once by the Levenberg--Marquardt algorithm. In the last two rows, the network that is trained for $n=8$ is used for larger $n$.}
\label{tab:shared}
\begin{tabular}{|c|c|c|c|c|c|}
\hline
trained for & used for & \multicolumn{2}{c|}{median} & \multicolumn{2}{c|}{maximum}\\ \cline{3-6}
$n=L$ & $n=L$ & network & finite section & network & finite section\\ \hline
$4$ & $4$ & $0.0583$ & $0.0577$ & $0.1406$ & $0.1383$\\ \hline
$8$ & $8$ & $0.0122$ & $0.0121$ & $0.0679$ & $0.0653$\\ \hline
$16$ & $16$ & $0.0031$ & $0.0008$ & $0.0182$ & $0.0164$\\ \hline
$8$ & $16$ & $0.0026$ & $0.0008$ & $0.0171$ & $0.0164$\\ \hline
$8$ & $32$ & $0.0024$ & $0.00004$ & $0.0164$ & $0.0011$\\ \hline
\end{tabular}
\end{table}

\begin{table}[t]
\centering
\setlength{\abovecaptionskip}{0pt}
\setlength{\belowcaptionskip}{7pt}
\setlength{\tabcolsep}{6.5pt}
\renewcommand{\arraystretch}{1.2}
\caption{The error $\|E\|$ in the operator norm and the relative $L^2$ error over the test shapes for $n=8$. HS, $L^2$ and OP stand for the Hilbert--Schmidt loss, the $L^2$ loss and the operator norm loss. For each network, the smallest median of the three losses is in bold.}
\label{tab:num}
\begin{tabular}{|c|c|c|c|c|c|c|c|}
\hline
network & \multicolumn{3}{c|}{DeepONet} & \multicolumn{3}{c|}{FNO} & finite\\ \cline{1-7}
loss & HS & $L^2$ & OP & HS & $L^2$ & OP & section\\ \hline
$\|E\|$ (median) & $\mathbf{0.0181}$ & $0.0220$ & $0.0203$ & $\mathbf{0.0136}$ & $0.0256$ & $0.0154$ & $0.0121$\\ \hline
$\|E\|$ (maximum) & $0.0825$ & $0.0825$ & $0.0775$ & $0.0622$ & $0.0859$ & $0.0650$ & $0.0653$\\ \hline
$L^2$ error (median) & $0.0646$ & $\mathbf{0.0567}$ & $0.0793$ & $0.0459$ & $\mathbf{0.0336}$ & $0.0646$ & $0.0267$\\ \hline
$L^2$ error (maximum) & $0.1930$ & $0.1896$ & $0.1866$ & $0.1272$ & $0.0784$ & $0.1372$ & $0.0717$\\ \hline
\end{tabular}
\end{table}

Table \ref{tab:num} compares the three losses \eqref{eq:HS}, \eqref{eq:L2} and \eqref{eq:OP} for $n=8$ with the same number of epochs, where the $L^2$ error is given by \eqref{eq:L2err}. For each network and each loss, we compared several initial learning rates in one training each by the median of $\|E\|$ over $500$ other shapes. For the FNO with the operator norm loss, we use the learning rate $0.0075$. In all other cases, the medians for the learning rates above are at most $3\%$ larger than the smallest ones. The $L^2$ loss gives smaller $L^2$ errors than the Hilbert--Schmidt loss, but the median of the errors in the operator norm is $1.9$ times as large for the FNO and $1.2$ times as large for the DeepONet. Hence, a smaller $L^2$ error does not imply a smaller error in the operator norm. The operator norm loss also gives larger medians of $\|E\|$ than the Hilbert--Schmidt loss for both networks. A possible reason is that the gradient of \eqref{eq:OP} with respect to the matrix of $P_{2n}EP_n$ involves only the largest singular value, while the gradient of \eqref{eq:HS} involves all of them. The maxima for the DeepONet do not distinguish the losses, since their ranges over the three trainings overlap.

To illustrate Corollary \ref{cor:res}, we compute the relative error of $(\lambda I-T_\mu)^{-1}$ in the operator norm for the networks in Table \ref{tab:num}. For $\lambda=0.55$, that is, for the conductivity $21$, the medians for the DeepONet and the FNO are $0.025$ and $0.018$ with the Hilbert--Schmidt loss, and $0.029$ and $0.035$ with the $L^2$ loss. For $\lambda=0.1+0.01i$, which is close to the spectrum, they are $0.184$ and $0.117$ with the Hilbert--Schmidt loss, and $0.208$ and $0.202$ with the $L^2$ loss. In this case, the maxima are larger than $1$, that is, a larger $n$ and a smaller error of the training are required for some shapes.

\section{Conclusion}\label{sec:con}
We have studied the approximation of the NP operator by DeepONets and FNOs in the operator norm, uniformly over classes of planar shapes. By transforming the NP operators to a fixed space, we characterized the families of operators that can be approximated by both networks, and we obtained the uniform approximation of the NP operator, its eigenvalues and its resolvent. By the structure of the kernel, both networks attain the rate $n^{-(1+\beta)}$ with an explicit bound on their size, and this rate is optimal for given $n$ and $L$. In the numerical experiments, the errors of the trained networks are close to those of the finite sections for small $n$, whereas the error of the training dominates for larger $n$. This error is much smaller for a branch net with shared parameters that is trained by a second order method, and this network can be used for larger $n$ than in the training.

Several questions remain open. The lower bound in Proposition \ref{prop:lower} is given in terms of $n$ and $L$, and the optimal rate in terms of the number of parameters is not known. It is also of interest to find a training method that attains the rate in Theorem \ref{thm:size} for general networks. If the boundary has corners, the essential spectrum of the NP operator contains an interval \cite{Perfekt:2017:ESN}, so that the NP operator is not compact and cannot be approximated in the operator norm by operators of finite rank such as $T_\mu^{\rm D}$ and $T_\mu^{\rm F}$. This case requires networks of a different form.

The extension to three dimensions is another subject of future work. For planar shapes, the kernel of the NP operator is continuous, and its matrix is computed by the discrete Fourier transform at low cost. In three dimensions, the kernel is weakly singular and the integrals are taken over surfaces, so that the computation of the matrix for each shape is much more expensive. Since a trained network only needs to be evaluated for a new shape, neural networks may be useful in this case if the NP operator is required for many shapes, for example, in inverse problems and shape optimization.

\medskip
\noindent {\bf Use of AI.} Claude (Anthropic) was used to prepare the proofs, code, figures and text. The authors take full responsibility for the content.

\appendix
\section{Proof of Proposition \ref{prop:cont}}\label{app:cont}
\begin{proof}
By \eqref{eq:gammaLip} and the compactness of $\mathcal F$, there is a positive constant $c$ such that $\gamma[\mu]\ge c$ for all $\mu\in\mathcal F$. In the following, $C$ denotes positive constants that do not depend on $\mu,\tilde\mu\in\mathcal F$. We consider the operators
$$
u\mapsto\Kst_{\partial\Omega_\mu}\big[u\circ\mu^{-1}\big]\circ\mu\qquad\mbox{and}\qquad u\mapsto\mathcal S_{\partial\Omega_\mu}\big[u\circ\mu^{-1}\big]\circ\mu
$$
on the unit circle from $H^{-1/2}$ into $H^{-1/2}$ and $H^{1/2}$, respectively. The set $\mathcal F$ satisfies the assumptions in \cite{Henriquez:2021:SHC}, so that both operators extend to bounded holomorphic functions of $\mu$ on the $\delta$-neighborhood of $\mathcal F$ in the complexification of $C^2$ for some $\delta>0$. By Cauchy's estimate if $\|\mu-\tilde\mu\|_{C^2}\le\frac\delta2$, and by the boundedness otherwise, they are Lipschitz continuous in $\mu\in\mathcal F$ with respect to the norm of $C^2$.

Since $U_\mu^{-1}[u]=(u/|\mu'|)\circ\mu^{-1}$, \eqref{eq:Sdef} and \eqref{eq:Hstar} give
$$
T_\mu[u]=|\mu'|\cdot\bigg(\Kst_{\partial\Omega_\mu}\Big[\frac u{|\mu'|}\circ\mu^{-1}\Big]\circ\mu\bigg)\qquad\mbox{and}\qquad S_\mu[u]=-2\pi\sum_{k\neq0}|k|\,\hat f_k\,e^{ik\cdot}
$$
with $f=\mathcal S_{\partial\Omega_\mu}\big[\frac u{|\mu'|}\circ\mu^{-1}\big]\circ\mu$, so that $\|S_\mu[u]\|_{-1/2}\le C\,\|f\|_{H^{1/2}}$. Since $|\mu'|\ge c$, the functions $|\mu'|$ and $|\mu'|^{-1}$ are Lipschitz continuous in $\mu\in\mathcal F$ with values in $C^1$, and the multiplication by a function of class $C^1$ is bounded on $H^{1/2}$, and by duality on $H^{-1/2}$, by a constant times its norm in $C^1$. Consequently,
\begin{equation}\label{eq:TSLip}
\|T_\mu-T_{\tilde\mu}\|+\|S_\mu-S_{\tilde\mu}\|\le C\,\|\mu-\tilde\mu\|_{C^2}\qquad\mbox{for }\mu,\tilde\mu\in\mathcal F.
\end{equation}

By Proposition \ref{prop:S}, \eqref{eq:TSLip} and the compactness of $\mathcal F$, we can decrease $c$ so that $cI\le S_\mu\le CI$ for all $\mu\in\mathcal F$. By the inequality of van Hemmen and Ando \cite{vanHemmen:1980:ITI},
$$
\big\|S_\mu^{1/2}-S_{\tilde\mu}^{1/2}\big\|\le\frac1{2\sqrt c}\,\|S_\mu-S_{\tilde\mu}\|\qquad\mbox{and}\qquad S_\mu^{-1/2}-S_{\tilde\mu}^{-1/2}=S_\mu^{-1/2}\big(S_{\tilde\mu}^{1/2}-S_\mu^{1/2}\big)S_{\tilde\mu}^{-1/2}.
$$
Hence, $S_\mu^{1/2}$, $T_\mu$ and $S_\mu^{-1/2}$ are bounded and Lipschitz continuous in $\mu\in\mathcal F$, and so is their product $X_\mu$.
\end{proof}

\section{Proof of Lemma \ref{lem:fno}}\label{app:fno}
\begin{proof}
For a $2\pi$-periodic function $\mu$ and $t\in\R$, let
$$
\mathbf z_\mu(t)=\big(e^{it},\,\hat\mu_{-L}e^{-iLt},\dots,\hat\mu_Le^{iLt}\big)\in\C^{2L+2}.
$$
The set $\mathcal J=\{\mathbf z_\mu(t):t\in[0,2\pi],\ \mu\in\mathcal F_L\}$ is compact. For $\mu\in\mathcal F_L$, both $e^{it}$ and $\mu$ are determined by $\mathbf z_\mu(t)$ and depend continuously on it, since $\hat\mu_l$ is the product of $e^{-ilt}$ and $\hat\mu_le^{ilt}$. Therefore,
$$
f_k(\mathbf z_\mu(t))=\sum_{0<|m|\le n}\Big|\frac mk\Big|^{1/2}\,\mathbf g[\mu]_{mk}\,e^{imt},\qquad0<|k|\le n,
$$
defines continuous functions $f_k$ on $\mathcal J$. Let $\mu$ be a continuous $2\pi$-periodic function with $\mu_L\in\mathcal F_L$. Since $\mathbf z_\mu=\mathbf z_{\mu_L}$ and $\mathbf g[\mu]=\mathbf g[\mu_L]$, \eqref{eq:TD} becomes
\begin{equation}\label{eq:fk}
T_\mu^{\rm D}[u](t)=\sum_{0<|k|\le n}\hat u_k\,f_k(\mathbf z_\mu(t))\qquad\mbox{with}\qquad\int_0^{2\pi}f_k(\mathbf z_\mu(t))\,dt=0.
\end{equation}

We identify $\C^{2L+2}$ with $\R^{4L+4}$ and apply \eqref{eq:Leshno} to $(f_k)_{0<|k|\le n}:\mathcal J\to\C^{2n}$. There are $p\in\N$, $a_j=(a_{jk})_{0<|k|\le n}\in\C^{2n}$, $\xi_j\in\R^{4L+4}$ and $\theta_j\in\R$, $1\le j\le p$, such that
\begin{equation}\label{eq:hk}
\mathbf h_k[\mu](t)=\sum_{j=1}^pa_{jk}\,\sigma\big(\xi_j\cdot\mathbf z_\mu(t)+\theta_j\big)\qquad\mbox{satisfies}\qquad\sup_{t\in\R}\big|\mathbf h_k[\mu](t)-f_k(\mathbf z_\mu(t))\big|<\frac\epsilon{n+1}
\end{equation}
for all $0<|k|\le n$ and all such $\mu$.

We next show that $\mathbf h=(\mathbf h_k)_{0<|k|\le n}$ is an FNO with one Fourier layer. We write $\xi_j=(\eta_j,\xi_{j,-L},\dots,\xi_{j,L})$ as an element of $\C^{2L+2}$. Then,
$$
\xi_j\cdot\mathbf z_\mu(t)+\theta_j=\mathrm{Re}\big[\overline{\eta_j}\,e^{it}\big]+\theta_j+\sum_{|l|\le L}\mathrm{Re}\Big[\overline{\xi_{j,l}}\,\hat\mu_l\,e^{ilt}\Big].
$$
The first two terms are the $j$-th component of the bias $b(t)$. Let $v=(\mathrm{Re}[\mu],\mathrm{Im}[\mu])$. Since $\overline{\hat\mu_l}$ is the Fourier coefficient of $\overline\mu$ with the index $-l$, the last sum is equal to $\sum_{|m|\le L}R_m\,\hat v_m\,e^{imt}$ for some matrices with $R_{-m}=\overline{R_m}$. Hence, $\mathbf h$ is the composition of the Fourier layer \eqref{eq:layer} with $Q=0$ and $M=L$ and a pointwise linear projection.

By \eqref{eq:TF} and \eqref{eq:fk}, the operator $T_\mu^{\rm F}-T_\mu^{\rm D}$ is of the form \eqref{eq:TF} with $\mathbf h_k[\mu](t)-f_k(\mathbf z_\mu(t))$ in place of $\mathbf h_k[\mu](t)$. Therefore, \eqref{eq:TFnorm} and \eqref{eq:hk} give
\[
\|T_\mu^{\rm F}-T_\mu^{\rm D}\|\le\sqrt{n(n+1)}\ \max_{0<|k|\le n}\,\sup_{t\in\R}\,\big|\mathbf h_k[\mu](t)-f_k(\mathbf z_\mu(t))\big|<\epsilon.\qedhere
\]
\end{proof}

\end{document}